\documentclass[11pt]{article}
\usepackage{lmodern}
\usepackage{indentfirst}
\usepackage{cite}
\usepackage[paper=a4paper,left=1.6cm,right=1.6cm,top=1.8cm,bottom=1.6cm,
 headheight=5.5pt,footskip=0.8cm,centering,includefoot]{geometry}
\usepackage{amsmath,amssymb,amsthm}
\usepackage{tikz}
\usepackage[colorlinks,linkcolor=red,citecolor=red,urlcolor=red]{hyperref}
\hypersetup{pdfauthor={Shuai Wang},
 pdftitle={A boundary obstruction to velocity regularity for the compressible Navier--Stokes equations in the unit disk}}
\allowdisplaybreaks
\DeclareMathOperator{\divv}{div}
\DeclareMathOperator{\curl}{curl}
\numberwithin{equation}{section}
\newtheorem{theorem}{Theorem}[section]
\newtheorem{lemma}{Lemma}[section]
\newtheorem{proposition}{Proposition}[section]
\theoremstyle{definition}
\newtheorem{definition}{Definition}[section]
\newtheorem{remark}{Remark}[section]

\begin{document}
\title{An ill-posedness problem for finite-energy weak solutions of the compressible Navier--Stokes equations under the no-slip boundary condition
\thanks{This work was supported by the Postgraduate Research and Innovation Project
of Chongqing (No. CYB260103).}}

\author{Shuai Wang{\thanks{\textit{E-mail address:} \texttt{swang238@163.com} (S. Wang).}}\\
\footnotesize School of Mathematics and Statistics, Southwest University, Chongqing 400715, P. R. China\\
 }

\date{}
\maketitle
\begin{abstract}
We establish an ill-posedness result for the isentropic compressible Navier--Stokes equations in the unit disk under the no-slip boundary condition. 
Suppose that the initial density has distinct one-sided limits at a point where a $C^1$ interface meets the boundary transversely.
For every weak solution in the finite-energy framework of Lions and Feireisl, the deformation tensor satisfies
$\mathbb D\mathbf{u}\notin L^1(0,T;L^\infty(\Omega\cap U))$ for any neighborhood $U$ of the contact point and any $T>0$ within the lifespan of the solution.
In particular, even for arbitrarily small density jumps, our result rules out a local analogue of the time-integrated Lipschitz estimates obtained 
for the Cauchy problem by Hoff (Comm. Pure Appl. Math. 55 (2002), pp. 1365--1407) and Danchin, Fanelli and Paicu (Anal. PDE 13 (2020), pp. 275--316).
The key to our proof is a necessary condition on the angular distribution of the initial pressure, which we derive using test fields adapted to the geometry
of the disk without tracking the evolution of the interface.
As a further application, we construct an initial density with constant trace and a single boundary singularity for which the same conclusion holds.
\end{abstract}



\begingroup
\small
\tableofcontents
\endgroup

%%%%%%%%%%%%%%%%%%%%%%%%%%%%%%%%%%%%%%%%%%%%%%%%%%%%%%%%%%%%%%%%%%%%%%%%%%%%%%%%
\section{Introduction}\label{sec1}

Let $\Omega=B_1(\mathbf{0})\subset\mathbb R^2$ be the unit disk.
For $T_0>0$, we consider the isentropic compressible Navier--Stokes equations
\begin{equation}\label{1.1}
 \begin{cases}
 \rho_t+\divv(\rho\mathbf{u})=0,\\
 (\rho\mathbf{u})_t+\divv(\rho\mathbf{u}\otimes\mathbf{u})+\nabla P(\rho)=\mathcal L\mathbf{u},
 \end{cases}
 \qquad (\mathbf{x},t)\in\Omega\times(0,T_0),
\end{equation}
where $\rho=\rho(\mathbf{x},t)\geq0$ and $\mathbf{u}=\mathbf{u}(\mathbf{x},t)=(u^1,u^2)^\top$ denote the density and velocity, respectively. 
The pressure is given by $P(\rho)=a\rho^\gamma$ with $a>0$ and $\gamma>1$.
The viscosity coefficients $\mu$ and $\lambda$ are constants satisfying $\mu>0$ and $\mu+\lambda\geq0$. 
Throughout the paper, we write
\begin{equation}\label{1.2}
 \mathcal L\mathbf{u}=\mu\Delta\mathbf{u}+(\mu+\lambda)\nabla\divv\mathbf{u}, \qquad \nu=2\mu+\lambda.
\end{equation}
The system \eqref{1.1} is supplemented with the initial and boundary conditions
\begin{align}
 (\rho,\rho\mathbf{u})|_{t=0}&=(\rho_0,\rho_0\mathbf{u}_0)\quad\text{in }\Omega,\label{1.3}\\
 \mathbf{u}&=\mathbf{0}\quad\text{on }\partial\Omega\times(0,T_0).\label{1.4}
\end{align}

\subsection{Motivation and main question}\label{motivation}

A distinctive feature of the compressible Navier--Stokes equations is the interplay between the parabolic smoothing of the velocity in the momentum equation \eqref{1.1}$_2$
and the transport structure of the continuity equation \eqref{1.1}$_1$. 
In particular, a jump in the density may persist under the flow and affect the regularity of the velocity through the pressure gradient $\nabla P(\rho)$.

Hoff's theory of weak solutions to the Cauchy problem \cite{Hoff95,Hoff95b} allows the initial density to have distinct one-sided limits across a hypersurface.
In the two-dimensional isothermal case ($\gamma=1$), Hoff \cite{Hoff02} constructed global weak solutions for which the density jump persists for all time while the velocity satisfies
\begin{equation}\label{1.5}
 \int_0^T\|\nabla\mathbf{u}(t)\|_{L^\infty(\mathbb R^2)}\,\mathrm{d}t<\infty\qquad\text{for every }T>0.
\end{equation}
Thus a density jump can persist even under a bi-Lipschitz flow. 
Hoff and Santos \cite{HS08} studied the propagation of one-sided limits in a broader class of weak solutions.

\begin{figure}[!htb]
\centering
\begin{tikzpicture}[line cap=round,line join=round, font=\small]
 \definecolor{wallInk}{RGB}{27,48,67}
 \definecolor{jumpBlue}{RGB}{27,86,137}
 \definecolor{contactRed}{RGB}{157,64,26}
 \definecolor{fluidBlue}{RGB}{228,240,250}
 \definecolor{fluidSand}{RGB}{251,241,224}
 \color{wallInk}
 \begin{scope}
  \fill[fluidSand] (0,0) circle (1.88cm);
  \draw[wallInk,line width=0.9pt] (0,0) circle (1.88cm);
  \draw[draw=jumpBlue,fill=fluidBlue,line width=1pt]
    (-0.58,0.46) .. controls (-0.45,1.17) and (0.52,1.39) .. (1.02,0.87)
    .. controls (1.52,0.35) and (1.22,-0.55) .. (0.67,-0.93)
    .. controls (0.12,-1.31) and (-0.37,-0.99) .. (-0.51,-0.52)
    .. controls (-0.59,-0.25) and (-0.65,0.08) .. (-0.58,0.46) -- cycle;
  \node at (-1.18,0) {$1-\delta$};
  \node at (0.40,0.09) {$1+\delta$};
  \node[jumpBlue] at (-0.68,1.09) {$\Gamma_0$};
  \node at (137:2.33) {$\partial\Omega$};
  \node[font=\normalsize] at (0,-2.38) {(a) Interior interface};
 \end{scope}
 \begin{scope}[xshift=7.1cm]
  \fill[fluidSand] (0,0) circle (1.88cm);
  \fill[fluidBlue] (0,-1.88) arc (-90:90:1.88cm) -- cycle;
  \draw[wallInk,line width=0.9pt] (0,0) circle (1.88cm);
  \draw[jumpBlue,line width=1pt] (0,-1.88) -- (0,1.88);
  \node at (-0.89,0) {$1-\delta$};
  \node at (0.89,0) {$1+\delta$};
  \node[jumpBlue] at (0.30,1.02) {$\Gamma_0$};
  \node at (137:2.33) {$\partial\Omega$};
  \fill[contactRed] (0,-1.88) circle (2.25pt);
  \fill[contactRed] (0,1.88) circle (2.25pt);
  \node[anchor=west,inner sep=1pt] at (0.38,-1.98) {$\mathbf{x}_*$};
  \node[font=\normalsize] at (0,-2.38) {(b) Transverse contact};
 \end{scope}
\end{tikzpicture}
\caption{Two interfaces with the same density jump $2\delta$.
The dots in (b) mark the contact points.}
\label{fig:contact}
\end{figure}
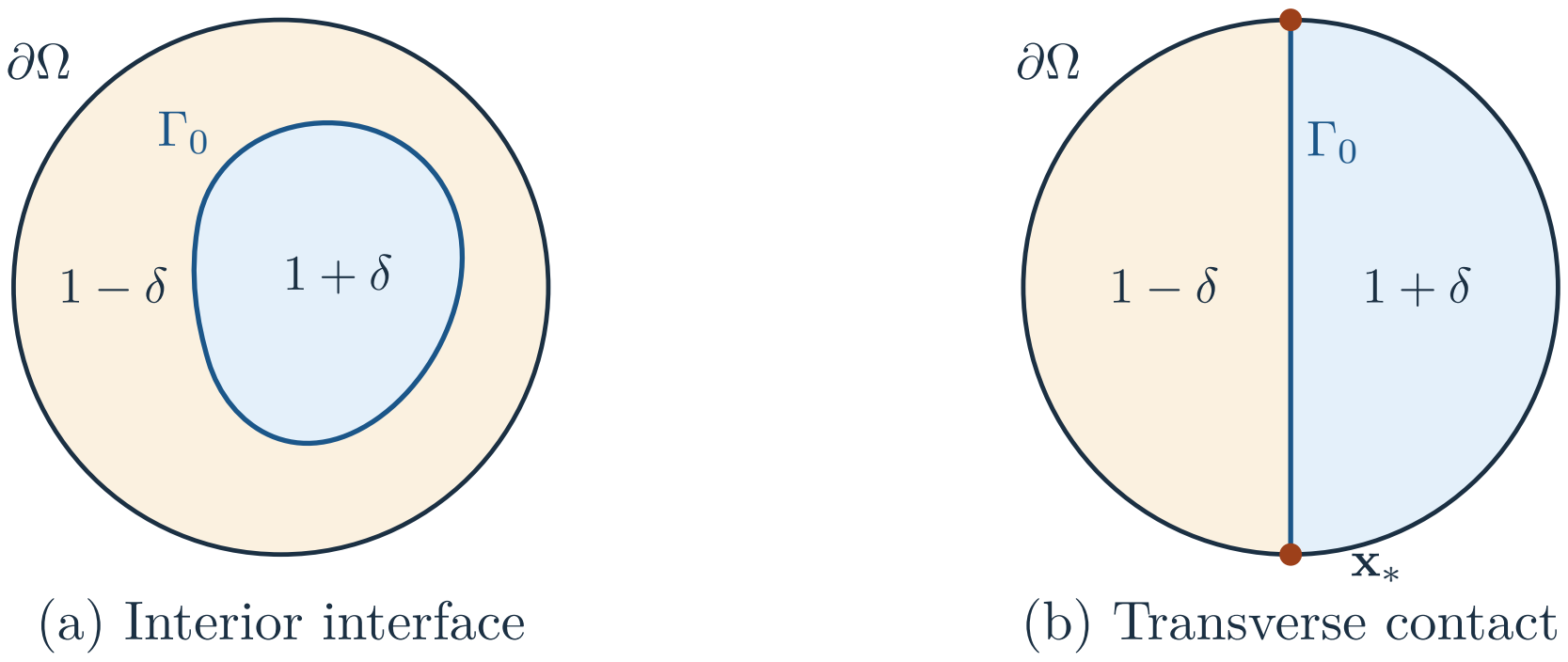

In a bounded domain, a density interface may lie entirely in the interior or meet the boundary. 
Figure~\ref{fig:contact} illustrates both cases in the unit disk, with densities $1+\delta$ and $1-\delta$ on either side of $\Gamma_0$, where $0<\delta<1$.

Danchin, Fanelli and Paicu \cite[Theorem~1.3 and Corollary~1.4]{DFP20} proved local well-posedness of the Cauchy problem for suitable data
with sufficiently small density jumps and obtained a short-time version of \eqref{1.5}. 
They suggested that their approach to tangential regularity might extend to the homogeneous Dirichlet problem for interfaces away from the wall, 
as in Figure~\ref{fig:contact}(a) (see \cite[p.~282, item~(2)]{DFP20}).

We are led to the following question for the configuration in Figure~\ref{fig:contact}(b), where the initial density jump reaches the wall.

\medskip
\noindent\textbf{(Q1)}\quad
\textit{Suppose that a $C^1$ curve $\Gamma_0$ meets the wall transversely at $\mathbf{x}_*$ and that $\rho_0$ has distinct one-sided limits there.
Does the no-slip problem \eqref{1.1}--\eqref{1.4} admit a finite-energy weak solution such that}
\[
 \nabla\mathbf{u}\in
 L^1(0,T;L^\infty(\Omega\cap B_{r_0}(\mathbf{x}_*)))
\]
\textit{for some $r_0>0$ and $0<T\leq T_0$?}

\subsection{Density jumps and the contact angle}\label{contactangle}

In Figure~\ref{fig:contact}(b), the no-slip condition \eqref{1.4} keeps the contact point $\mathbf{x}_*$ fixed,
while the portion of the interface inside the disk is carried by the flow. 
The angle at which the interface meets the wall at $\mathbf{x}_*$ may therefore change with time.

To describe the evolution of the density and velocity along particle trajectories, we introduce the material
derivative $D_t=\partial_t+\mathbf{u}\cdot\nabla$ and write \eqref{1.1}, for smooth solutions, in the form
\begin{equation}\label{1.6}
 D_t\rho=-\rho\divv\mathbf{u},\qquad \mathcal L\mathbf{u}=\nabla P(\rho)+\rho D_t\mathbf{u}.
\end{equation}
The velocity transports the density interface, while the pressure jump across the interface in turn influences the velocity. 
Hoff and Perepelitsa \cite{HP09} studied a simplified model of this interaction in the half-plane with a no-slip boundary. 
Their model is obtained formally from \eqref{1.6} by neglecting compression and inertia and taking $\mathcal L=\Delta$ and $P(\rho)=\rho$.

As they observed, the density here plays a role analogous to that of the vorticity in the two-dimensional incompressible Euler equations. 
The two systems read, respectively,
\begin{equation}\label{1.7}
 \begin{cases}
 D_t\rho=0,\\
 \Delta\mathbf{u}=\nabla\rho,
 \end{cases}
 \qquad\qquad
 \begin{cases}
 D_t\omega=0,\\
 \Delta\mathbf{u}=\nabla^\perp\omega,
 \end{cases}
\end{equation}
where $\omega=\curl\mathbf{u}=\partial_1u^2-\partial_2u^1$ and $\nabla^\perp=(-\partial_2,\partial_1)^\top$.
In both systems, the velocity is recovered from a transported scalar by solving an elliptic problem.
The classical theory of planar vortex patches (for which $\omega$ is a nonzero constant in a moving region and vanishes outside it) \cite{Chemin93,BC93}
may thus shed light on the evolution of density interfaces.
For the model on the left of \eqref{1.7}, Hoff and Perepelitsa \cite{HP09} proved that an initially transverse interface may become tangent to the wall instantaneously.
They later established a similar result for the compressible system \eqref{1.1} in the half-plane under a Navier
boundary condition \cite{HP12}. 
See also \cite{Hoff05} for weak solutions in a half-space and \cite{P16} for interfaces with corners.

The role of the contact angle can also be seen from the jump conditions across a density interface.
Following Hoff \cite[Section 1.1]{Hoff02}, consider a piecewise smooth solution with continuous velocity across a smooth moving interface. 
On either side,
\eqref{1.1}$_2$ reads
\begin{equation}\label{1.8}
 \rho D_t\mathbf{u}=\nabla F+\mu\nabla^\perp\omega,
 \qquad F=\nu\divv\mathbf{u}-P(\rho),
\end{equation}
where $F$ is the effective viscous flux. 
Denote the jump by $[\,\cdot\,]$ and a unit tangent by $\boldsymbol\tau$.
Differentiating the common velocity trace along the interface and balancing the normal stress give, respectively,
\begin{equation}\label{1.9}
 [\nabla\mathbf{u}]\boldsymbol\tau=\mathbf{0},
 \qquad
 \nu[\divv\mathbf{u}]=[P(\rho)].
\end{equation}
Thus a pressure jump in the interior can be balanced by a jump in $\divv\mathbf{u}$ while $F$ remains continuous.

Suppose now that at some positive time the interface meets the wall and that $\nabla\mathbf{u}$ and $P(\rho)$ have continuous one-sided limits up to the contact point.
By the no-slip condition \eqref{1.4}, $[\nabla\mathbf{u}]\boldsymbol\tau_w=\mathbf{0}$, where $\boldsymbol\tau_w$ is a unit tangent to the wall.
If the contact is transverse, $\boldsymbol\tau$ and $\boldsymbol\tau_w$ are linearly independent, 
so that \eqref{1.9} implies $[\nabla\mathbf{u}]=\mathbf{0}$ and hence $[P(\rho)]=0$ at the contact point. 
Under these regularity assumptions, a nonzero pressure jump can therefore persist at the wall only if the interface becomes tangent to it.

For weak solutions, however, it is not clear \textit{a priori} whether the contact angle is even well defined at positive times.

\subsection{Velocity regularity for the no-slip problem}\label{noslipreg}

One issue in the global existence theory for the no-slip problem is how much regularity of the initial density is required near the boundary. 
In a half-space, Perepelitsa \cite{P14} constructed global weak solutions for small perturbations of a constant equilibrium with positive density. 
An additional H\"older condition on $\rho_0$ adapted to the boundary allows interior jumps but requires their strength to tend to zero as they approach the wall. 
This condition is compatible with an interface lying entirely in the interior, as in Figure~\ref{fig:contact}(a).

The finite-energy weak solution theory of Lions \cite{Lions98} and Feireisl, Novotn\'y and Petzeltov\'a \cite{FNP01} allows for vacuum and provides the natural density bound $\rho\in L^\infty(0,T;L^\gamma)$.
More recently, under a suitable smallness assumption on the initial energy, global weak solutions with higher regularity have been constructed in an $L^p$
framework for the density, with $4\gamma<p<\infty$, without imposing any additional H\"older regularity on $\rho_0$ near the wall.
The author and Zhong \cite{WZhalf} treated the half-plane problem, allowing for unbounded densities and vacuum both in the interior and at infinity. 
In the unit disk, global weak solutions were constructed in \cite{HXY24}.
The integrability requirement on $\rho_0$ was subsequently relaxed from $p=12\gamma/(\gamma-1)$ to any $p>4\gamma$ in \cite{WZdisk}, where the geometry of the disk was also exploited 
to derive an explicit representation of the harmonic component of the effective viscous flux in terms of the pressure.

We now turn to the regularity of the velocity near a point where an initial density interface meets the wall transversely, as in Figure~\ref{fig:contact}(b).
A closely related result for the no-slip problem in the half-plane is due to Perepelitsa \cite{P10}.
He considered piecewise constant initial densities $\rho_0\in L^\infty(\mathbb R^2_+)$ with a straight interface of positive finite slope near the contact point.
Even when $\nabla\mathbf{u}_0\in L^\infty(\mathbb R^2_+)$, every weak solution in the class considered there satisfies
\begin{equation}\label{1.10}
 \nabla\mathbf{u}\notin L^\infty(0,T;L^\infty(\mathbb R^2_+)) \qquad\text{for every }T>0.
\end{equation}

The time integrability of the velocity gradient in \textup{(Q1)} also plays an important role in the continuation theory for fluid flows.
Ponce \cite{Ponce85} and Huang, Li and Xin \cite{HLX11} established blowup criteria for the three-dimensional incompressible Euler equations
and barotropic compressible Navier--Stokes equations, respectively.  
More precisely, in both cases, if the maximal time of existence $T^*$ is finite, then even the symmetric part of the velocity gradient satisfies
\begin{equation}\label{1.11}
 \lim_{T\uparrow T^*}\int_0^T\|\mathbb D\mathbf{u}(t)\|_{L^\infty}\,\mathrm{d}t=\infty,
 \qquad
 \mathbb D\mathbf{u}=\frac12\big(\nabla\mathbf{u}+(\nabla\mathbf{u})^\top\big).
\end{equation}

Motivated by \eqref{1.11}, we consider the following refinement of \textup{(Q1)}.

\medskip
\noindent\textbf{(Q2)}\quad
\textit{Under the same assumptions on $\Gamma_0$ and $\rho_0$ as in \textup{(Q1)}, does the no-slip problem
\eqref{1.1}--\eqref{1.4} admit a finite-energy weak solution such that}
\[
 \int_0^T
 \|\mathbb D\mathbf{u}(t)\|_{L^\infty
 (\Omega\cap B_{r_0}(\mathbf{x}_*))}
 \,\mathrm{d}t<\infty
\]
\textit{for some $r_0>0$ and $0<T\leq T_0$?}
\medskip

Our first result gives a negative answer to \textup{(Q2)} and hence to \textup{(Q1)}.

\subsection{Main results}

We fix some notation used throughout the paper.
\begin{itemize}
\item When the spatial domain of a function space is omitted, it is understood to be $\Omega$.
The same notation is used for spaces of scalar, vector and matrix fields.
For integers $k\geq0$ and $1\leq q\leq\infty$, we write
\[
 L^q=L^q(\Omega),\qquad W^{k,q}=W^{k,q}(\Omega),\qquad H^k=W^{k,2},\qquad H_0^1=\overline{C_c^\infty(\Omega)}^{\,H^1}.
\]

\item For $A,B\in\mathbb R^{2\times2}$, we write $A:B=\operatorname{tr}(AB^\top)$ and
$|A|=(A:A)^{1/2}$. We set $f_+=\max\{f,0\}$ and denote the characteristic function
of a set $E$ by $\mathbf{1}_E$. The spatial mean of $f$ is denoted by
$\bar f=|\Omega|^{-1}\int_\Omega f\,\mathrm{d}\mathbf{x}$.

\item
\begin{minipage}[t]{.595\linewidth}
By rotation, we may take $\mathbf{x}_*=(0,-1)^\top$.
We use coordinates centered at this point, taking the tangent and the inward normal as the $s$- and $h$-axes, respectively.
\setlength{\abovedisplayskip}{5pt}
\setlength{\belowdisplayskip}{5pt}
\begin{equation}\label{1.12}
 \begin{gathered}
 \mathbf{y}=\mathbf{x}-\mathbf{x}_*=(s,h)^\top=r(\cos\theta,\sin\theta)^\top,\\
 B_r=B_r(\mathbf{x}_*),\quad U=\Omega\cap B_{r_0},\quad r_0>0.
 \end{gathered}
\end{equation}
The angle $\theta$ is measured from the positive $s$-axis.
In Figure~\ref{fig:coords}, the ray $\theta=\alpha$ is tangent to $\Gamma_0$ at $\mathbf{x}_*$.
\end{minipage}\hfill%
\begin{minipage}[t]{.395\linewidth}
\vspace{-.90\baselineskip}
\centering
\begin{tikzpicture}[scale=.72,>=stealth,font=\small,
                    line cap=round,line join=round]
 \definecolor{profileBlue}{RGB}{35,87,138}
 \definecolor{profileRust}{RGB}{164,76,34}
 \coordinate (O) at (0,0);
 \coordinate (A) at (100:3);
 \coordinate (C) at ({0.985/tan(58)},.985);
 \coordinate (D) at (.442,1.97);
 \coordinate (X) at (31:2.66);
 \begin{pgfinterruptboundingbox}
 \begin{scope}
  \clip (0,5) circle (5);
  \fill[black!6] (O) .. controls (C) and (D) .. (A)
        arc (100:180:3) -- cycle;
  \fill[profileBlue!10] (O) .. controls (C) and (D) .. (A)
        arc (100:0:3) -- cycle;
  \draw[black!35] (O) circle (3);
 \end{scope}
 \end{pgfinterruptboundingbox}
 \draw[->,black!70] (-3.12,0)--(3.24,0)
       node[right,inner sep=1.5pt,text=black] {$s$};
 \draw[->,black!65] (O)--(0,3.32)
       node[right,inner sep=1.5pt,text=black] {$h$};
 \draw[thick] (O) arc (-90:-127:5) node[above left=-1.6pt] {$\partial\Omega$};
 \draw[thick] (O) arc (-90:-53:5);
 \draw[black!33,densely dotted] (O|-X)--(X)--(X|-O);
 \draw[thick,profileBlue] (O) .. controls (C) and (D) .. (A)
       node[above left=-1pt] {$\Gamma_0$};
 \draw[black!70,dashed] (O)--(58:3.12)
       node[above right=-1pt,text=black] {$\theta=\alpha$};
 \draw[profileRust,semithick] (O)--(X)
       node[pos=.76,below right=-1pt] {$r$};
 \draw[->,profileRust,semithick] (.84,0) arc (0:31:.84);
 \node[profileRust] at (18:1.09) {$\theta$};
 \draw[->] (1.32,0) arc (0:58:1.32);
 \node at (44:1.55) {$\alpha$};
 \fill[profileRust] (X) circle (1.55pt)
       node[above=-1pt,xshift=-1.4pt,text=black] {$\mathbf{x}$};
 \fill (O) circle (1.45pt) node[below=1pt] {$\mathbf{x}_*$};
\end{tikzpicture}
\par
\setlength{\abovecaptionskip}{2pt}
\makeatletter
\def\@captype{figure}
\makeatother
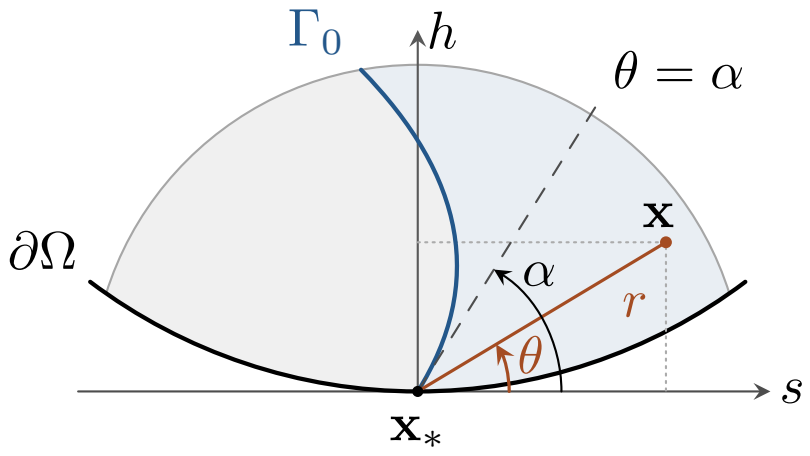
\caption{Local coordinates at $\mathbf{x}_*$.}
\label{fig:coords}
\end{minipage}

\item $C$ denotes a generic positive constant, and $A\lesssim B$ means $A\leq CB$.
\end{itemize}

The following definition specifies the class of weak solutions to \eqref{1.1}--\eqref{1.4} considered in this paper.

\begin{definition}\label{weakdef}
Let $T_0>0$, $0\leq\rho_0\in L^1$ and $\rho_0\mathbf{u}_0\in L^1$.
We write $(\rho,\mathbf{u})\in \mathcal S_{T_0}(\rho_0,\mathbf{u}_0)$ if
\begin{equation}\label{1.13}
 0\leq\rho\in L^\infty(0,T_0;L^\gamma),\qquad \mathbf{u}\in L^2(0,T_0;H_0^1),
\end{equation}
and the following two identities hold.
\begin{align}
 &\int_0^{T_0}\!\!\int_\Omega
 \rho(\varphi_t+\mathbf{u}\cdot\nabla\varphi)\,\mathrm{d}\mathbf{x}\,\mathrm{d}t
 +\int_\Omega\rho_0\varphi(\mathbf{x},0)\,\mathrm{d}\mathbf{x}=0,\label{1.14}\\
 &\int_0^{T_0}\!\!\int_\Omega
 \big(\rho\mathbf{u}\cdot\boldsymbol\psi_t+
 \rho\mathbf{u}\otimes\mathbf{u}:\nabla\boldsymbol\psi+
 P(\rho)\divv\boldsymbol\psi\big)\,\mathrm{d}\mathbf{x}\,\mathrm{d}t
 +\int_\Omega\rho_0\mathbf{u}_0\cdot\boldsymbol\psi(\mathbf{x},0)\,\mathrm{d}\mathbf{x}\notag\\
 &\qquad=\int_0^{T_0}\!\!\int_\Omega\big(\mu\nabla\mathbf{u}:\nabla\boldsymbol\psi+
 (\mu+\lambda)\divv\mathbf{u}\divv\boldsymbol\psi\big)\,\mathrm{d}\mathbf{x}\,\mathrm{d}t.\label{1.15}
\end{align}
Here $\varphi$ and $\boldsymbol\psi$ are smooth on $\overline\Omega\times[0,T_0)$ and vanish near $t=T_0$, with $\boldsymbol\psi=\mathbf{0}$ on $\partial\Omega\times[0,T_0)$.
\end{definition}

We first consider a transverse interface with distinct limiting densities at the wall.

\begin{theorem}\label{t1.1}
Assume that
\begin{equation}\label{1.16}
 0\leq\rho_0\in L^\gamma,\qquad \sqrt{\rho_0}\mathbf{u}_0\in L^2.
\end{equation}
Let $\Gamma_0$ be a regular $C^1$ arc meeting $\partial\Omega$ transversely at $\mathbf{x}_*$ and dividing $\Omega\cap B_d$ into two regions $\Omega_1$ and $\Omega_2$ for some $d>0$. 
Suppose that there are distinct constants $\rho_1,\rho_2\geq0$ such that
\begin{equation}\label{1.17}
 \lim_{r\downarrow0} \|\rho_0-\rho_i\|_{L^\infty(\Omega_i\cap B_r)}=0, \qquad i=1,2 .
\end{equation}
Then for any $T_0>0$, every solution $(\rho,\mathbf{u})\in\mathcal S_{T_0}(\rho_0,\mathbf{u}_0)$ satisfies
\begin{equation}\label{1.18}
 \int_0^T\|\mathbb D\mathbf{u}(t)\|_{L^\infty(U)}\,\mathrm{d}t=\infty\qquad\text{for all }r_0>0\text{ and }0<T\leq T_0.
\end{equation}
\end{theorem}

In Figure~\ref{fig:contact}(b), where $\Gamma_0$ is a diameter and $\rho_0$ is constant on each half-disk, the limiting density at $\mathbf{x}_*$ is a step function of the angle of approach.
To isolate the effect of the boundary singularity, we construct an initial density that is smooth up to the boundary except at $\mathbf{x}_*$, 
where it has distinct directional limits despite its constant boundary trace.

\begin{theorem}\label{t1.2}
Let $\bar\rho>0$ and $0<\delta<\bar\rho$. In the coordinates \eqref{1.12}, define
\begin{equation}\label{1.19}
 \rho_0(\mathbf{x})=\bar\rho+\delta\,\frac{s(2h-r^2)}{r^2}=\bar\rho+\delta\big(\sin(2\theta)-r\cos\theta\big),
 \qquad \mathbf{x}\in\Omega.
\end{equation}
Then $\rho_0$ is smooth on $\overline\Omega\setminus\{\mathbf{x}_*\}$ and has mean $\bar\rho$. 
Moreover,
\[
 \rho_0\geq\bar\rho-\delta>0\quad\text{in }\Omega,
 \qquad
 \rho_0=\bar\rho\quad\text{on }\partial\Omega\setminus\{\mathbf{x}_*\},
\]
and for every $1\leq p<2$,
\begin{equation}\label{1.20}
 \|\rho_0-\bar\rho\|_{W^{1,p}}+\|\rho_0-\bar\rho\|_{L^\infty}\leq C_p\delta.
\end{equation}

For any $\mathbf{u}_0\in L^2$ and $T_0>0$, every solution $(\rho,\mathbf{u})\in\mathcal S_{T_0}(\rho_0,\mathbf{u}_0)$ satisfies
\begin{equation}\label{1.21}
 \int_0^T\|\mathbb D\mathbf{u}(t)\|_{L^\infty(U)}\,\mathrm{d}t=\infty
 \qquad\text{for all }r_0>0\text{ and }0<T\leq T_0.
\end{equation}
\end{theorem}

Several remarks are in order.

\begin{remark}\label{actual}
The existence of global finite-energy weak solutions for the initial data in Theorems~\ref{t1.1} and~\ref{t1.2} follows from the Lions--Feireisl theory \cite{Lions98,FNP01}. 
In particular, taking $\mathbf{u}_0=\mathbf{0}$ and $\rho_0$ as in Figure~\ref{fig:contact}(b) or in \eqref{1.19} with $\bar\rho=1$,
the initial energy relative to the constant state $(1,\mathbf{0})$ is $O(\delta^2)$.
Thus both \eqref{1.18} and \eqref{1.21} hold even for arbitrarily small initial energy.
\end{remark}

\begin{remark}
In the approach of Danchin, Fanelli and Paicu \cite{DFP20}, tangential regularity of the initial density along a nondegenerate family of vector fields
plays a crucial role in deriving an estimate of the form \eqref{1.5}. 
In Figure~\ref{fig:contact}(b), any continuous vector field tangent to both $\Gamma_0$ and $\partial\Omega$ must vanish at $\mathbf{x}_*$. 
Theorem~\ref{t1.1} further shows that such an estimate cannot hold in any neighborhood of $\mathbf{x}_*$.
These observations suggest that the propagation of tangential regularity up to a transverse contact point may require additional arguments.
\end{remark}

\begin{remark}
For uniformly bounded initial energy, the energy inequality yields
\[
 \|\divv\mathbf{u}\|_{L^2(\Omega\times(0,T))}^2\leq C(\mu+\lambda)^{-1}\to0
 \qquad\text{as }\lambda\to\infty.
\]
In this limit, the continuity equation \eqref{1.1}$_1$ formally reduces to $D_t\rho=0$, as in the simplified model of Hoff and Perepelitsa in \eqref{1.7}.

Danchin and Mucha \cite{DM17} justified the convergence to the homogeneous incompressible Navier--Stokes equations in the whole space. 
On the two-dimensional torus, they subsequently established the inhomogeneous incompressible limit, first for densities bounded
away from vacuum \cite{DM19} and later allowing for vacuum \cite{DM23}. 
For a corresponding result on Hoff-type weak solutions in two-dimensional bounded domains under Navier-slip boundary conditions, see \cite{WWZ2}.
\end{remark}

\begin{remark}
A related density patch problem arises in the inhomogeneous incompressible Navier--Stokes equations.
Lions \cite[pp.~33--34]{Lions96} raised the question of whether a density patch surrounded by vacuum retains its boundary regularity under the flow.
See \cite{DMvac} for this case and \cite{LZ19} for the case of positive densities on both sides of the interface.
\end{remark}

\subsection{Strategy of the proof}\label{strategy}

We now outline the main ideas and difficulties in the proofs of Theorems~\ref{t1.1} and~\ref{t1.2}.
Our aim is to derive, under the local regularity assumption $\mathbb D\mathbf{u}\in L^1(0,T;L^\infty(U))$,
a necessary condition on the angular distribution of the initial pressure near $\mathbf{x}_*$.
This condition is violated by the initial data in both theorems.

To see how this condition arises, consider first the setting of Theorem~\ref{t1.1}.
By the strict monotonicity of $P$, the density jump in \eqref{1.17} gives rise to a pressure jump at $\mathbf{x}_*$. 
As discussed in Section~\ref{contactangle}, applying the stress balance \eqref{1.9} at positive times
would require information on the evolution of the interface and the one-sided limits of $\nabla\mathbf{u}$. 
We therefore seek to detect the initial pressure jump directly from the weak formulation.

To this end, suppose that for some $r_0>0$ and $0<T\leq T_0$,
\[
 \mathcal A(T)=\int_0^T M(t)\,\mathrm{d}t<\infty, \qquad M(t)=\|\mathbb D\mathbf{u}(t)\|_{L^\infty(U)}.
\]
Motivated by the pressure term in \eqref{1.15}, we consider, for a spatial test field $\boldsymbol\phi$, the integral
\[
 J_0=\int_\Omega P(\rho_0)\divv\boldsymbol\phi\,\mathrm{d}\mathbf{x}.
\]
The main difficulty is to determine how large $|J_0|$ can be made by a suitable choice of $\boldsymbol\phi$
near $\mathbf{x}_*$ while keeping the convective and viscous terms in \eqref{1.15} under control.
We then compare the resulting growth of $|J_0|$ with the upper bound imposed by the weak equations under the assumption $\mathcal A(T)<\infty$.

\medskip
\noindent\textbf{Detecting the initial pressure jump.}
To motivate the construction of the test field, we first consider the case where the initial interface $\Gamma_0$ is the diameter $s=0$, as in Figure~\ref{fig:contact}(b).
Suppose that $\rho_0=\rho_1$ for $s>0$ and $\rho_0=\rho_2$ for $s<0$. 
For $0<4\varepsilon<R$ with $R$ small, let $\boldsymbol\phi$ be a smooth vector field supported in $\{\varepsilon\leq r\leq R\}$ and vanishing on $\partial\Omega$.
Since the initial pressure is constant on each half-disk, integration by parts leaves only the flux across the diameter,
\[
 J_0=\big(P(\rho_2)-P(\rho_1)\big) \int_\varepsilon^R\phi^1(0,h)\,\mathrm{d}h.
\]

To detect the pressure jump, we seek a test field whose flux across the diameter tends to infinity as $\varepsilon\downarrow0$ with $R$ fixed. 
We first consider the restriction imposed by the convective term in \eqref{1.15}. 
Given a local upper bound on $\rho$, Hardy's inequality shows that $|\nabla\boldsymbol\phi| \lesssim r^{-2}$ suffices to control this term uniformly in both radii (see \eqref{4.2}).
Since $\phi^1(0,R)=0$, integration along the diameter gives
\[
 |\phi^1(0,h)|\lesssim\int_h^R\frac{\mathrm{d}\tau}{\tau^2} \leq\frac1h.
\]
Thus the flux grows at most logarithmically under this gradient bound. 

The remaining difficulty is to control the viscous term while retaining this logarithmic growth. 
Since both $\mathbf u$ and $\boldsymbol\phi$ vanish on $\partial\Omega$, integration by parts allows us to transfer the Lam\'e operator from $\mathbf u$ to $\boldsymbol\phi$.
We begin with the Laplacian in \eqref{1.2} and seek a harmonic vector field whose normal component on the diameter is $1/h$.

For the moment, we replace the circular boundary by its tangent line $h=0$ at $\mathbf{x}_*$ and omit the radial cutoffs. 
Since $h=r$ on the diameter, extending $1/h$ along semicircles centered at $\mathbf{x}_*$ gives $1/r$ (see Figure~\ref{fig:flux}(a)). 
To satisfy the zero boundary condition on $h=0$ while preserving this profile on the diameter, we multiply $1/r$ by $\sin\theta$. 
Observe that the resulting function $\sin\theta/r=h/r^2=\partial_h\log r$ is harmonic for $r>0$.
Thus, with $\mathbf e_1=(1,0)^\top$, we obtain
\[
 \mathbf W_0=\frac h{r^2}\mathbf e_1,\qquad \Delta\mathbf W_0=\mathbf0,\qquad \divv\mathbf W_0=-\frac{\sin(2\theta)}{r^2}.
\]
Indeed, the remaining term $\mathcal L\mathbf W_0=(\mu+\lambda)\nabla\divv\mathbf W_0$ is of order $r^{-3}$. 
Using the local estimate $|\mathbf u|\lesssim rM(t)$ in \eqref{3.4}, we obtain
\[
 \int_{\Omega\cap\{\varepsilon<r<R\}} |\mathbf u\cdot\mathcal L\mathbf W_0|\,\mathrm{d}\mathbf{x}
 \lesssim M(t)\int_\varepsilon^R\frac{\mathrm{d}r}{r}=M(t)\log\frac R\varepsilon.
\]
Thus a direct estimate of the viscous term introduces the same logarithm as in $J_0$. 
We are therefore led to modify $\mathbf W_0$ (so as to eliminate the $1/r$ singularity in the above radial integral) and seek a test field $\boldsymbol\phi$ satisfying
\begin{equation}\label{1.22}
 \underbrace{\int_\varepsilon^R\phi^1(0,h)\,\mathrm{d}h=\log\frac R\varepsilon+O(1)}_{\text{pressure jump}},
 \qquad
 \underbrace{\vphantom{\int_\varepsilon^R}r^2|\nabla\boldsymbol\phi|\lesssim1}_{\text{convection}},
 \qquad
 \underbrace{\vphantom{\int_\varepsilon^R}\int_\Omega r|\mathcal L\boldsymbol\phi|\,\mathrm{d}\mathbf{x}\lesssim1}_{\text{viscosity}}.
\end{equation}

The key is to cancel $\mathcal L\mathbf W_0$ while preserving both the flux across the diameter and the pressure weight $\divv\mathbf W_0$. 
Observe that a radial field $H\mathbf y$ is tangent to every ray from $\mathbf{x}_*$ and hence leaves the flux unchanged (see Figure~\ref{fig:flux}(b)). 
To preserve the pressure weight as well, we require $H\mathbf y$ to be divergence-free.
Since $\mathcal L(H\mathbf y)=\mu\Delta(H\mathbf y)$ in this case, it suffices to find $H$ such that, for $r>0$,
\[
 \divv(H\mathbf y)=0,\qquad \Delta(H\mathbf y)=-\nabla\divv\mathbf W_0.
\]

To meet the second condition, recall that $\Delta(H\mathbf y)=2\nabla H$ whenever $H$ is harmonic.
In our earlier work with Zhong on the disk \cite[proof of Lemma~2.5]{WZdisk}, we used this identity to derive a representation of the pressure-induced harmonic component of the effective viscous flux.
Since $\divv\mathbf W_0$ is itself harmonic, it is natural to set
\[
 H=-\frac12\divv\mathbf W_0
 =-\frac12\partial_s\left(\frac h{r^2}\right)
 =\frac{sh}{r^4}.
\]
To see why this choice also meets the first condition, observe that $h/r^2$ is $\pi$ times the Poisson kernel of the half-plane. 
In our earlier work \cite[Lemma~2.6, (2.14)--(2.15)]{WZhalf}, 
we used Euler's identity for this kernel to simplify the boundary terms in the Green representation of the effective viscous flux.
Here we apply the same identity to its tangential derivative.
Indeed, since $H$ is homogeneous of degree $-2$, we have
\[
 \divv(H\mathbf y)=2H+\mathbf y\cdot\nabla H=0.
\]
Thus $\mathcal L(H\mathbf y)=-\mu\nabla\divv\mathbf W_0$, and the desired cancellation is achieved by setting
\begin{equation}\label{1.23}
 \mathbf W=\mathbf W_0+\frac{\mu+\lambda}{\mu}H\mathbf y=\frac h{r^2}\left(\mathbf e_1+\frac{\mu+\lambda}{\mu}\frac{s\mathbf y}{r^2}\right),
 \qquad
 \divv\mathbf W=-\frac{\sin(2\theta)}{r^2}, \qquad \mathcal L\mathbf W=\mathbf0.
\end{equation}

It remains to adapt $\mathbf W$ to the geometry of the disk.
Since the circle is given by $r^2=2h$, we replace the factor $h/r^2$ in \eqref{1.23} by $h/r^2-1/2$.
The resulting field $\boldsymbol\Phi$ vanishes on $\partial\Omega$ away from $\mathbf{x}_*$ (see \eqref{4.9}).
The correction $\boldsymbol\Phi-\mathbf W$ is homogeneous of degree zero and hence introduces no additional logarithmic growth (see \eqref{4.10}).

The construction in Section~\ref{sec4-1} may be summarized as follows.
\[
 \frac1h
 \xrightarrow{\;\text{along semicircles}\;}
 \frac1r
 \xrightarrow{\;\times\sin\theta\,\mathbf e_1\;}
 \mathbf W_0
 \xrightarrow{\;\text{radial correction}\;}
 \mathbf W
 \xrightarrow{\;h/r^2\,\mapsto\,h/r^2-1/2\;}
 \boldsymbol\Phi.
\]
Finally, applying the radial cutoff $\chi$ in \eqref{4.11}, we obtain an admissible test field $\boldsymbol\phi=\chi\boldsymbol\Phi$ satisfying \eqref{1.22}. 
In particular, the angular weight in \eqref{1.23} is preserved up to a bounded error in $J_0$ (see \eqref{4.15}),
\[
 J_0=-\int_{\Omega\cap\{\varepsilon<r<R\}}P(\rho_0)\frac{\sin(2\theta)}{r^2}\,\mathrm{d}\mathbf{x}+O(1).
\]

We briefly comment on the appearance of the angular factor $\sin(2\theta)$ in $J_0$. 
Recall the Dirichlet Lam\'e decomposition in our earlier work with Zhong on the disk \cite[Section~2.2]{WZdisk}.
As shown in Appendix~\ref{app}, the boundary kernel for the pressure-induced harmonic component of the effective viscous flux has angular factor $\cos(2\theta)$,
while harmonic conjugation gives $\sin(2\theta)$ for the corresponding vorticity kernel.
Interestingly, the field $\mathbf W$ in \eqref{1.23} itself admits a simple representation in terms of the Poisson kernel for the Lam\'e system in the half-plane. 
Indeed, up to a normalization constant, it coincides with the tangential column of the Poisson kernel (see \eqref{A.2}).

To see the significance of the two angular factors, consider an interface with tangent ray $\theta=\alpha$.
Since both factors have zero mean on $(0,\pi)$, it suffices to compare
\begin{equation}\label{1.24}
 \int_0^\alpha\cos(2\theta)\,\mathrm{d}\theta
 =\sin\alpha\cos\alpha,
 \qquad
 \int_0^\alpha\sin(2\theta)\,\mathrm{d}\theta
 =\sin^2\alpha.
\end{equation}
The first integral vanishes for the diameter, whereas the second is positive for every $0<\alpha<\pi$ and hence detects every transverse jump. 
The same kernel $sh/r^4$ also appears in the analysis of the two-dimensional Euler equations \cite[Lemma~3.1]{KS14}. 
For a related observation on the role of the second angular Fourier modes in the appearance of logarithmic terms, see \cite[Remark~2.12]{EJ20}.

\medskip
\noindent\textbf{Local estimates from the deformation tensor.}
It remains to justify the two local estimates used above, namely, $|\mathbf u|\lesssim rM(t)$ for the viscous term and an upper bound on $\rho$ for the convective term.
Indeed, since $\mathbf z^\top\nabla\mathbf u\,\mathbf z =\mathbf z^\top\mathbb D\mathbf u\,\mathbf z$, integration along a segment gives
\begin{equation}\label{1.25}
 \big|(\mathbf u(\mathbf x,t)-\mathbf u(\mathbf x-\mathbf z,t))\cdot\mathbf z\big|\leq M(t)|\mathbf z|^2
\end{equation}
for almost every $t$ and any two Lebesgue points of the zero extension of $\mathbf u$ near $\mathbf x_*$ (see Lemma~\ref{l3.1}).
Taking $\mathbf x-\mathbf z$ outside the disk, we control the projection of $\mathbf u(\mathbf x,t)$ along $\mathbf z$.
Two such segments in the independent directions shown in Figure~\ref{fig:projections} yield $|\mathbf u|\leq C_u rM(t)$.

Suppose that $\rho_0\leq\widehat\rho$ in $\Omega\cap B_{R_0}$ for some small $R_0>0$.
For a smooth flow, one can trace particles near $\mathbf x_*$ back to time zero to determine whether this local bound applies (cf.~\cite{P10}).
More precisely, set
\[
 R(t)=R_0e^{-C_u\mathcal A(t)},\qquad B(t)=\widehat\rho e^{2\mathcal A(t)}.
\]
The velocity estimate ensures that a particle in $B_{R(t)}$ at time $t$ started in $B_{R_0}$.
For weak solutions, we use a cutoff $\zeta(r/R(t))$ to compare $\rho$ with $B(t)$ without tracing particle paths (see Figure~\ref{fig:cutoff}). 
Since $R(t)\to R_0$ as $t\downarrow0$, this yields \eqref{3.12} in a fixed neighborhood of $\mathbf x_*$ for short times.
With this bound at hand, we renormalize the continuity equation with $P$ to derive the pressure equation \eqref{3.13} with initial value $P(\rho_0)$.

\medskip
\noindent\textbf{A necessary condition on the initial pressure.}
We now return to the estimate of $J_0$.
To retain the initial pressure and eliminate the initial momentum, we test \eqref{3.13} and \eqref{1.15}, respectively, with
\[
 \varphi=\xi_T\divv\boldsymbol\phi,\qquad \boldsymbol\psi=-\xi_T'\boldsymbol\phi,
\]
where $\xi_T$ is the time cutoff in \eqref{4.17}.
With this choice, $\partial_t\varphi+\divv\boldsymbol\psi=0$, so that the pressure term in \eqref{1.15} cancels with the time derivative term in \eqref{3.13}.
Moreover, since $\xi_T'(0)=0$ and $\xi_T(0)=T$, the only remaining initial term is $TJ_0$.

By \eqref{1.22} and the local estimates above, only the compression and transport terms in \eqref{3.13} may grow logarithmically.
However, both integrands are bounded by $C\xi_T(t)M(t)/r^2$, so that (see \eqref{4.19})
\[
 \int_0^T\!\!\int_\Omega \xi_T P(\rho)\Big(\underbrace{(\gamma-1)|\divv\mathbf u\,\divv\boldsymbol\phi|}_{\text{compression}}
 +\underbrace{|\mathbf u\cdot\nabla\divv\boldsymbol\phi|}_{\text{transport}}\Big)\,\mathrm{d}\mathbf{x}\,\mathrm{d}t
 \lesssim\underbrace{\int_0^T\xi_T(t)M(t)\,\mathrm{d}t}_{\leq T\mathcal A(T)}\log\frac R\varepsilon.
\]
The remaining terms on the right-hand side of \eqref{4.18} are bounded uniformly in both radii for each fixed $T$.
Thus, dividing \eqref{4.16} in Lemma~\ref{l4.2} by $T\log(R/\varepsilon)$ and letting $\varepsilon/R\downarrow0$ with $T$ fixed, we obtain
\begin{equation}\label{1.26}
 \limsup_{\varepsilon/R\downarrow0}\frac{|J_0|}{\log(R/\varepsilon)}\leq C\mathcal A(T).
\end{equation}
Since the left-hand side is independent of $T$ and $\mathcal A(T)\to0$ as $T\downarrow0$, it must vanish.
Rewriting \eqref{4.15} in polar coordinates, we thus obtain the necessary condition \eqref{5.1} on the initial pressure (see Proposition~\ref{necessary}).
In particular, if $g(\theta)=\lim_{r\downarrow0}\rho_0(r,\theta)$ exists for almost every $\theta\in(0,\pi)$, then
\[
 \int_0^\pi P(g(\theta))\sin(2\theta)\,\mathrm{d}\theta=0.
\]

The remainder of the paper is organized as follows. Section~\ref{sec2} collects some preliminary results.
Assuming that $\mathcal A(T)<\infty$ and that $\rho_0$ is bounded near $\mathbf x_*$ (see \eqref{3.1}),
we establish the local estimates and derive the pressure equation in Section~\ref{sec3}. 
In Section~\ref{sec4}, we construct the test field and combine the two weak equations to estimate $J_0$. 
In Section~\ref{sec5}, we derive the necessary condition in Proposition~\ref{necessary} and prove Theorems~\ref{t1.1} and~\ref{t1.2} by contradiction.
Finally, Appendix~\ref{app} provides further insight into the construction of the test field by relating the choice of the angular factor to our earlier work
\cite{WZdisk} and identifying the connection between $\mathbf W$ and the Poisson kernel for the Lam\'e system.

%%%%%%%%%%%%%%%%%%%%%%%%%%%%%%%%%%%%%%%%%%%%%%%%%%%%%%%%%%%%%%%%%%%%%%%%%%%%%%%%
\section{Preliminaries}\label{sec2}

In this section we recall two inequalities for functions with zero trace and a simple fact concerning the initial value in a weak formulation.

\begin{lemma}\label{l2.1}
Let $v\in H_0^1$ and $2<q<\infty$. Then
\begin{gather}
 \|v\|_{L^q}\leq C_q\|v\|_{L^2}^{2/q}\|\nabla v\|_{L^2}^{1-2/q}
 \leq C_q\|\nabla v\|_{L^2},\label{2.1}\\
 \int_\Omega\frac{|v|^2}{r^2}\,\mathrm{d}\mathbf{x}
 \leq\int_\Omega\frac{|v|^2}{h^2}\,\mathrm{d}\mathbf{x}
 \leq 4\int_\Omega|\partial_h v|^2\,\mathrm{d}\mathbf{x}.\label{2.2}
\end{gather}
Here $r$ and $h$ are as in \eqref{1.12}, and $C_q$ depends only on $q$ and $\Omega$.
\end{lemma}

\begin{proof}
Estimate \eqref{2.1} follows from the Gagliardo--Nirenberg and Poincar\'e inequalities \cite{AF2003}.

Since $r\geq h>0$ in $\Omega$, it suffices to apply the one-dimensional Hardy inequality \cite[Theorem 327]{HLP52} in the $h$-direction.
Indeed, for $v\in C_c^\infty(\Omega)$, integration by parts in $h$ gives
\[
 \int_\Omega\frac{|v|^2}{h^2}\,\mathrm{d}\mathbf{x}=2\int_\Omega\frac{v}{h}\,\partial_h v\,\mathrm{d}\mathbf{x}
 \leq 2\left(\int_\Omega\frac{|v|^2}{h^2}\,\mathrm{d}\mathbf{x}\right)^{1/2}\left(\int_\Omega|\partial_h v|^2\,\mathrm{d}\mathbf{x}\right)^{1/2}.
\]
For general $v\in H_0^1$, choose $v_k\in C_c^\infty(\Omega)$ such that $v_k\to v$ in $H_0^1$ and a.e. in $\Omega$.
Applying Fatou's lemma to $|v_k|^2/h^2$ and using the strong convergence of $\partial_h v_k$ in $L^2$, we obtain \eqref{2.2}.
\end{proof}

We next recall a consequence of the one-dimensional Sobolev theorem which allows us to recover initial values from weak formulations.

\begin{lemma}\label{l2.2}
Let $f,g\in L^1(0,T)$ and $f_0\in\mathbb R$. Assume that
\begin{equation}\label{2.3}
 \int_0^T\big(f(t)\xi'(t)+g(t)\xi(t)\big)\,\mathrm{d}t+f_0\xi(0)=0
\end{equation}
for any $\xi\in C_c^\infty([0,T))$.
Then $f$ admits an absolutely continuous representative on $[0,T]$ satisfying
\begin{equation}\label{2.4}
 f(t)=f_0+\int_0^t g(\tau)\,\mathrm{d}\tau,\qquad 0\leq t\leq T.
\end{equation}
\end{lemma}

\begin{proof}
Taking first $\xi\in C_c^\infty(0,T)$ in \eqref{2.3}, we obtain $f'=g$ in $\mathcal D'(0,T)$.
Since $f,g\in L^1(0,T)$, it follows that $f\in W^{1,1}(0,T)$. 
Thus $f$ admits an absolutely continuous representative on $[0,T]$ (see \cite[Chapter 8]{Brezis11}).

To identify the initial value, we now choose $\xi\in C_c^\infty([0,T))$ such that $\xi(0)=1$.
Since $\xi$ vanishes near $t=T$, integration by parts gives
\[
 \int_0^T f(t)\xi'(t)\,\mathrm{d}t
 =\left.f(t)\xi(t)\right|_0^T
 -\int_0^T f'(t)\xi(t)\,\mathrm{d}t
 =-f(0)-\int_0^T g(t)\xi(t)\,\mathrm{d}t.
\]
Comparing with \eqref{2.3}, we find $f(0)=f_0$. Integrating $f'=g$ over $(0,t)$ now yields \eqref{2.4}.
\end{proof}

%%%%%%%%%%%%%%%%%%%%%%%%%%%%%%%%%%%%%%%%%%%%%%%%%%%%%%%%%%%%%%%%%%%%%%%%%%%%%%%%
\section{Local estimates for the continuity equation}\label{sec3}

In this section we derive the pressure equation near $\mathbf{x}_*$ with initial value $P(\rho_0)$. 
The main step is to show that the density remains locally bounded for short times.

Let $(\rho,\mathbf{u})\in\mathcal S_{T_0}(\rho_0,\mathbf{u}_0)$ and fix $r_0>0$ and $0<T\leq T_0$. With $U=\Omega\cap B_{r_0}$ as in \eqref{1.12}, we write
\[
 M(t)=\|\mathbb D\mathbf{u}(t)\|_{L^\infty(U)},\qquad \mathcal A(t)=\int_0^t M(\tau)\,\mathrm{d}\tau .
\]
Throughout this section we assume that, for some $r_{\rm in}>0$ and $\widehat\rho>0$,
\begin{equation}\label{3.1}
 0\leq\rho_0\leq\widehat\rho\quad\text{a.e. in }\Omega\cap B_{r_{\rm in}},
 \qquad M\in L^1(0,T),\qquad R_0:=\frac18\min\{r_0,r_{\rm in},1\}.
\end{equation}
We extend $\rho_0$, $\rho$ and $\mathbf{u}$ by zero outside $\Omega$, keeping the same notation (cf.~\cite[Lemma 6.8]{NS04}).
With this convention, \eqref{1.14} takes the form
\begin{equation}\label{3.2}
 \int_0^T\!\!\int_{\mathbb R^2}
 \rho(\varphi_t+\mathbf{u}\cdot\nabla\varphi)\,\mathrm{d}\mathbf{x}\,\mathrm{d}t
 +\int_{\mathbb R^2}\rho_0\varphi(\mathbf{x},0)\,\mathrm{d}\mathbf{x}=0
\end{equation}
for any $\varphi\in C_c^\infty(\mathbb R^2\times[0,T))$.
We may thus mollify the continuity equation \eqref{1.1}$_1$ in space up to the boundary.
Let $j\in C_c^\infty(\mathbb R^2)$ be a nonnegative radial function with $\operatorname{supp}j\subset\{|\mathbf{z}|<1\}$ and $\int_{\mathbb R^2}j(\mathbf{z})\,\mathrm{d}\mathbf{z}=1$.
For $\sigma>0$, we write
\[
 f_\sigma(\mathbf{x},t)=(j_\sigma*f)(\mathbf{x},t)
 =\int_{\mathbb R^2}j_\sigma(\mathbf{z})f(\mathbf{x}-\mathbf{z},t)\,\mathrm{d}\mathbf{z},
 \qquad j_\sigma(\mathbf{z})=\sigma^{-2}j(\mathbf{z}/\sigma).
\]

\subsection{Velocity estimates near the boundary}

We first derive two estimates for the velocity near $\mathbf{x}_*$ in terms of the deformation tensor $\mathbb D\mathbf{u}$.

\begin{lemma}\label{l3.1}
Assume \eqref{3.1}. Then for a.e. $t\in(0,T)$,
\begin{equation}\label{3.3}
 \big|(\mathbf{u}(\mathbf{x},t)-\mathbf{u}(\mathbf{x}-\mathbf{z},t))\cdot\mathbf{z}\big|\leq M(t)|\mathbf{z}|^2
\end{equation}
for a.e. $(\mathbf{x},\mathbf{z})$ with $\mathbf{x},\mathbf{x}-\mathbf{z}\in B_{2R_0}$, and
\begin{equation}\label{3.4}
 |\mathbf{u}(\mathbf{x},t)|\leq C_u|\mathbf{x}-\mathbf{x}_*|M(t),
 \qquad |\divv\mathbf{u}(\mathbf{x},t)|\leq 2M(t)
 \quad\text{for a.e. }\mathbf{x}\in B_{2R_0},
\end{equation}
where $C_u\geq 2$ is an absolute constant.
\end{lemma}

\begin{proof}
Fix $t\in(0,T)$ such that $\mathbf{u}(\cdot,t)\in H_0^1$ and $M(t)<\infty$, and suppress the time variable in $\mathbf{u}$.
By the density of $C_c^\infty(\Omega)$ in $H_0^1$, the zero extension of $\mathbf{u}$ belongs to $H^1(\mathbb R^2)$, with
weak gradient given by the zero extension of $\nabla\mathbf{u}$.
In particular,
\[
 \|\mathbb D\mathbf{u}\|_{L^\infty(B_{r_0})}=M(t),\qquad
 |\divv\mathbf{u}|=|\operatorname{tr}(\mathbb D\mathbf{u})|\leq 2M(t)
 \quad\text{a.e. in }B_{r_0}.
\]

To prove \eqref{3.3}, we first consider the mollified velocity $\mathbf{u}_\sigma$. 
We work in $B_{6R_0}$ to allow for segments with one endpoint outside $B_{2R_0}$. Since $6R_0+\sigma<r_0$ for $0<\sigma<R_0$, we have
\begin{equation}\label{3.5}
 \mathbb D\mathbf{u}_\sigma=j_\sigma*\mathbb D\mathbf{u},\qquad
 \|\mathbb D\mathbf{u}_\sigma\|_{L^\infty(B_{6R_0})}\leq M(t).
\end{equation}
For any $\mathbf{x},\mathbf{x}-\mathbf{z}\in B_{6R_0}$, integration along the segment joining them gives
\begin{equation}\label{3.6}
\begin{aligned}
 \big|[\mathbf{u}_\sigma(\mathbf{x})-\mathbf{u}_\sigma(\mathbf{x}-\mathbf{z})]\cdot\mathbf{z}\big|
 &=\left|\int_0^1\mathbf{z}^{\top}\nabla\mathbf{u}_\sigma(\mathbf{x}-\tau\mathbf{z})\mathbf{z}\,\mathrm{d}\tau\right|\\
 &=\left|\int_0^1\mathbf{z}^{\top}\mathbb D\mathbf{u}_\sigma(\mathbf{x}-\tau\mathbf{z})\mathbf{z}\,\mathrm{d}\tau\right|
 \leq M(t)|\mathbf{z}|^2,
\end{aligned}
\end{equation}
where we have used \eqref{3.5} and the identity $\mathbf{z}^\top A\mathbf{z}=0$ for any skew-symmetric matrix $A$.
Letting $\sigma\downarrow0$ in \eqref{3.6}, we obtain \eqref{3.3} whenever both endpoints in $B_{2R_0}$ are Lebesgue points of $\mathbf{u}$. 
By Fubini's theorem and translation invariance of Lebesgue measure, this holds for a.e. such pair $(\mathbf{x},\mathbf{z})$.

To estimate $\mathbf{u}$ itself, we take one endpoint of the segment in \eqref{3.6} outside the disk.
Fix a Lebesgue point $\mathbf{x}\in\Omega\cap B_{2R_0}$ of $\mathbf{u}$ and write $\mathbf{x}-\mathbf{x}_*=(s,h)^\top$ and $r=|\mathbf{x}-\mathbf{x}_*|$.
Let $\mathbf{v}$ be any unit vector such that $\mathbf{x}-2r\mathbf{v}\notin\overline{\Omega}$.
By the zero extension, $\mathbf{u}_\sigma(\mathbf{x}-2r\mathbf{v})=\mathbf{0}$ for all sufficiently small $\sigma$.
Since $|\mathbf{x}-2r\mathbf{v}-\mathbf{x}_*|\leq 3r<6R_0$, taking $\mathbf{z}=2r\mathbf{v}$ in \eqref{3.6} implies
\[
 2r|\mathbf{u}_\sigma(\mathbf{x})\cdot\mathbf{v}|\leq 4r^2M(t).
\]
Dividing by $2r$ and letting $\sigma\downarrow0$, we arrive at
\begin{equation}\label{3.7}
 |\mathbf{u}(\mathbf{x})\cdot\mathbf{v}|\leq 2rM(t).
\end{equation}
To bound both components of $\mathbf{u}(\mathbf{x})$ by \eqref{3.7}, we choose the two linearly independent directions shown in Figure~\ref{fig:projections},
\[
 \mathbf{v}_1=(0,1)^\top,\qquad \mathbf{v}_2=\frac{1}{\sqrt{2}}(1,1)^\top.
\]
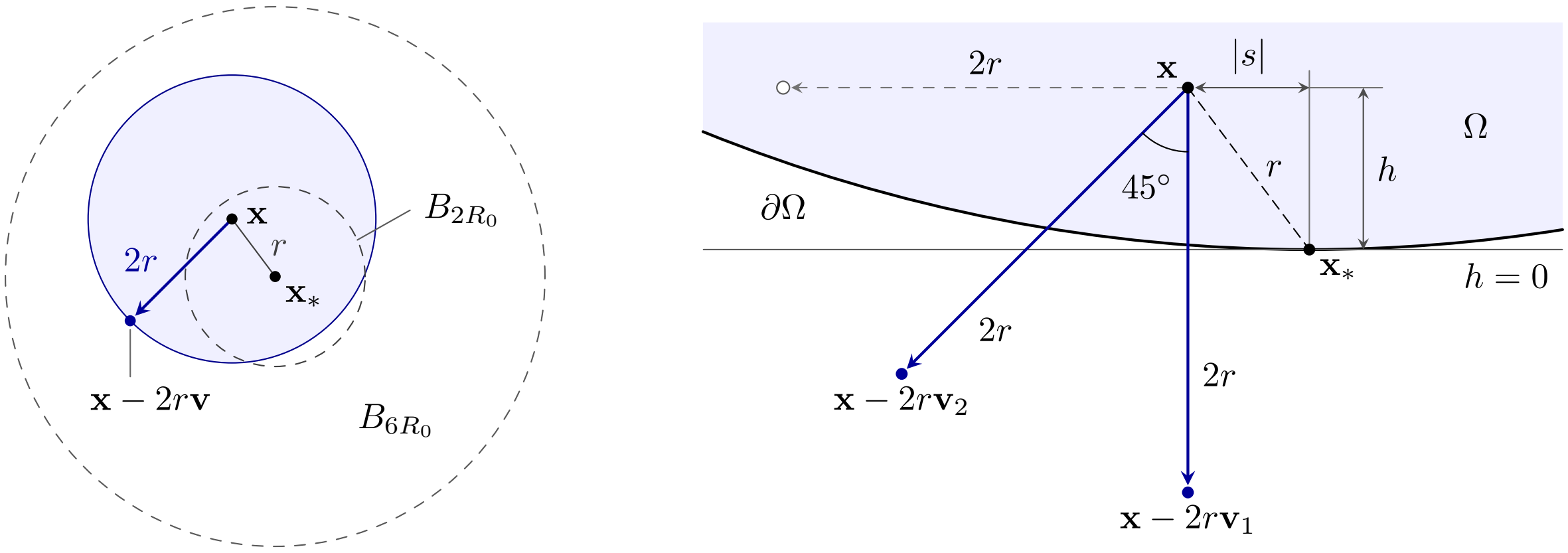
\begin{figure}[!htb]
\centering
\begin{tikzpicture}[scale=1.12,>=stealth,font=\small,line cap=round,line join=round]
\begin{scope}
 \coordinate (O) at (0,0);
 \coordinate (X) at (-.384,.512);
 \path (X) ++(-135:1.28) coordinate (Y);
 \draw[black!65,dashed] (O) circle (2.4);
 \filldraw[fill=blue!6,draw=blue!55!black,thin] (X) circle (1.28);
 \draw[black!75,dashed] (O) circle (.8);
 \draw[black!75] (O)--(X) node[midway,right=1pt] {$r$};
 \draw[blue!60!black,thick,->,shorten >=2pt] (X)--(Y)
     node[pos=.62,above left=-1pt] {$2r$};
 \fill (O) circle (1.4pt) node[below right=-1pt] {$\mathbf{x}_*$};
 \fill (X) circle (1.4pt);
 \node at (-.16,.54) {$\mathbf{x}$};
 \fill[blue!60!black] (Y) circle (1.4pt);
 \draw[black!60,thin] (Y) ++(0,-.08)--(-1.289,-.89);
 \node at (-1.11,-1.10) {$\mathbf{x}-2r\mathbf{v}$};
 \draw[black!65,thin] (24:.8)--(1.2,.59) node[right,text=black] {$B_{2R_0}$};
 \node at (1.08,-1.28) {$B_{6R_0}$};
\end{scope}
\begin{scope}[xshift=9.2cm,yshift=.24cm]
 \coordinate (P) at (0,0);
 \coordinate (Q) at (-1.08,1.44);
 \path (Q) ++(-90:3.6) coordinate (N);
 \path (Q) ++(-135:3.6) coordinate (D);
 \path (Q) ++(180:3.6) coordinate (H);
 \fill[blue!6] (P) arc (-90:-112:14.4) |- (2.253,2.02)
    -- (2.253,.1773) arc (-81:-90:14.4) -- cycle;
 \draw[thick] (P) arc (-90:-112:14.4);
 \draw[thick] (P) arc (-90:-81:14.4);
 \node at (1.48,1.1) {$\Omega$};
 \node at (-4.68,.38) {$\partial\Omega$};
 \draw[black!65,thin] (-5.39,0)--(2.25,0) node[below left,text=black] {$h=0$};
 \draw[black!55,dashed,->,shorten >=2.3pt] (Q)--(H) node[midway,above,text=black] {$2r$};
 \draw[black!65,fill=white] (H) circle (1.6pt);
 \draw[black!55,thin] (0,0)--(0,1.59) (-.03,1.44)--(.65,1.44);
 \draw[black!70,<->] (.48,0)--(.48,1.44) node[right,midway,text=black] {$h$};
 \draw[black!70,<->,shorten <=2pt] (Q)--(0,1.44) node[above,midway,text=black] {$|s|$};
 \draw[densely dashed] (Q)--(P) node[midway,right=1pt] {$r$};
 \draw[blue!60!black,thick,->,shorten >=2pt] (Q)--(N) node[pos=.71,right,text=black] {$2r$};
 \draw[blue!60!black,thick,->,shorten >=2pt] (Q)--(D) node[pos=.77,below right=-1pt,text=black] {$2r$};
 \draw[thin] (Q) ++(-135:.57) arc (-135:-90:.57);
 \path (Q) ++(-112.5:.95) node {$45^\circ$};
 \fill (Q) circle (1.5pt) node[above left=-1pt] {$\mathbf{x}$};
 \fill (P) circle (1.5pt) node[below right=-1pt] {$\mathbf{x}_*$};
 \fill[blue!60!black] (N) circle (1.5pt) node[below,text=black] {$\mathbf{x}-2r\mathbf{v}_1$};
 \fill[blue!60!black] (D) circle (1.5pt) node[below,text=black] {$\mathbf{x}-2r\mathbf{v}_2$};
\end{scope}
\end{tikzpicture}
\caption{For $r<2R_0$, the closed ball of radius $2r$ about $\mathbf{x}$
lies in $B_{6R_0}$ (left). The segments in the directions $-\mathbf{v}_1$
and $-\mathbf{v}_2$ end below the tangent at $\mathbf{x}_*$ (right).}
\label{fig:projections}
\end{figure}

Since $h\leq r$, the two endpoints have negative $h$-coordinates $h-2r$ and $h-\sqrt2\,r$, respectively, and hence lie outside $\overline\Omega$.
Applying \eqref{3.7} gives
\[
 |u^2(\mathbf{x})|=|\mathbf{u}(\mathbf{x})\cdot\mathbf{v}_1|\leq 2rM(t),\qquad
 |u^1(\mathbf{x})+u^2(\mathbf{x})|=\sqrt2\,|\mathbf{u}(\mathbf{x})\cdot\mathbf{v}_2|\leq 2\sqrt2\,rM(t).
\]
This, together with the zero extension of $\mathbf{u}$, yields \eqref{3.4} and completes the proof.
\end{proof}

\subsection{Local renormalization of the continuity equation}

We now turn to the evolution of the pressure near $\mathbf{x}_*$.
Since $\rho P'(\rho)=\gamma P(\rho)$, the continuity equation \eqref{1.1}$_1$ formally yields
\[
 \partial_t P(\rho)+\divv(P(\rho)\mathbf{u})+(\gamma-1)P(\rho)\divv\mathbf{u}=0.
\]
To justify this identity for weak solutions, we follow the renormalization argument of DiPerna and Lions \cite{DL89}
(see also \cite{Lions98,FNP01} and \cite[Lemmas 6.7 and 6.9]{NS04}).

The first step is to estimate the commutator arising from spatial mollification of \eqref{3.2}. 
Since $j$ is radial, only the component of $\mathbf{u}(\mathbf{x},t)-\mathbf{u}(\mathbf{x}-\mathbf{z},t)$
along $\mathbf{z}$ enters the scalar product with $\nabla j_\sigma(\mathbf{z})$. 
This is precisely the component estimated in \eqref{3.3}.

\begin{lemma}\label{l3.2}
Assume \eqref{3.1}. For each $\mathbf{x}\in\mathbb R^2$, $\rho_\sigma(\mathbf{x},\cdot)$ admits an absolutely continuous
representative with $\rho_\sigma(\mathbf{x},0)=(j_\sigma*\rho_0)(\mathbf{x})$.
Moreover, for $0<\sigma<R_0/2$,
\begin{gather}
 \partial_t\rho_\sigma+\divv(\rho_\sigma\mathbf{u})=C_\sigma
 \quad\text{in }B_{R_0}\times(0,T),
 \qquad
 C_\sigma=\divv(\rho_\sigma\mathbf{u})-\divv((\rho\mathbf{u})_\sigma),
 \label{3.8}\\*
 \lim_{\sigma\downarrow0}\int_0^T\!\!\int_{B_{R_0}}|C_\sigma|\,\mathrm{d}\mathbf{x}\,\mathrm{d}t=0.
 \label{3.9}
\end{gather}
\end{lemma}

\begin{proof}
We first recover the initial value of the mollified density.
To this end, for fixed $\sigma>0$ and $\mathbf{x}\in\mathbb R^2$, we take $\varphi(\mathbf{y},t)=j_\sigma(\mathbf{x}-\mathbf{y})\beta(t)$
in \eqref{3.2}, where $\beta\in C_c^\infty([0,T))$.
Noting that
$\nabla_{\mathbf{y}}j_\sigma(\mathbf{x}-\mathbf{y})
=-\nabla_{\mathbf{x}}j_\sigma(\mathbf{x}-\mathbf{y})$,
we obtain
\[
\begin{aligned}
 \int_{\mathbb R^2}\rho\mathbf{u}\cdot\nabla_{\mathbf{y}}\varphi
 \,\mathrm{d}\mathbf{y}
 &=-\beta(t)\int_{\mathbb R^2}\rho\mathbf{u}\cdot
 \nabla_{\mathbf{x}}j_\sigma(\mathbf{x}-\mathbf{y})\,\mathrm{d}\mathbf{y}\\
 &=-\beta(t)\divv_{\mathbf{x}}\int_{\mathbb R^2}
 j_\sigma(\mathbf{x}-\mathbf{y})(\rho\mathbf{u})(\mathbf{y},t)
 \,\mathrm{d}\mathbf{y}
 =-\divv((\rho\mathbf{u})_\sigma)(\mathbf{x},t)\beta(t).
\end{aligned}
\]
Consequently, \eqref{3.2} yields
\[
 \int_0^T\Big(\rho_\sigma(\mathbf{x},t)\beta'(t)
 -\divv((\rho\mathbf{u})_\sigma)(\mathbf{x},t)\beta(t)\Big)
 \,\mathrm{d}t
 +(j_\sigma*\rho_0)(\mathbf{x})\beta(0)=0.
\]
By \eqref{1.13}, \eqref{2.1} and H\"older's inequality, $\rho,\rho\mathbf{u}\in L^1(\mathbb R^2\times(0,T))$.
For fixed $\sigma>0$, Young's inequality for convolutions yields
\[
 \|\rho_\sigma(t)\|_{L^\infty(\mathbb R^2)}
 +\|\nabla\rho_\sigma(t)\|_{L^\infty(\mathbb R^2)}
 \leq C(\sigma)\|\rho(t)\|_{L^1(\mathbb R^2)},\qquad
 \|\divv((\rho\mathbf{u})_\sigma)(t)\|_{L^\infty(\mathbb R^2)}
 \leq C(\sigma)\|(\rho\mathbf{u})(t)\|_{L^1(\mathbb R^2)}.
\]
Hence, for each $\mathbf{x}\in\mathbb R^2$, both $\rho_\sigma(\mathbf{x},\cdot)$ and $\divv((\rho\mathbf{u})_\sigma)(\mathbf{x},\cdot)$ belong to $L^1(0,T)$. 
It follows from Lemma \ref{l2.2} that
$\rho_\sigma(\mathbf{x},\cdot)$ admits an absolutely continuous representative satisfying
\begin{equation}\label{3.10}
 \rho_\sigma(\mathbf{x},t)=(j_\sigma*\rho_0)(\mathbf{x})
 -\int_0^t\divv((\rho\mathbf{u})_\sigma)(\mathbf{x},\tau)
 \,\mathrm{d}\tau .
\end{equation}
Since $\rho\in L^\infty(0,T;L^1(\mathbb R^2))$, the above estimates and \eqref{3.10} give, for each fixed $\sigma>0$,
\begin{equation}\label{3.11}
 \rho_\sigma\in W^{1,1}(B_{R_0}\times(0,T)),\qquad
 \rho_\sigma,\ \nabla\rho_\sigma\in L^\infty(B_{R_0}\times(0,T)).
\end{equation}
Differentiating \eqref{3.10} with respect to $t$ and adding $\divv(\rho_\sigma\mathbf{u})$ to both sides, we obtain \eqref{3.8}.

To prove \eqref{3.9}, fix $t\in(0,T)$ such that $\rho(\cdot,t)\in L^1(\mathbb R^2)$ and the estimates in Lemma \ref{l3.1} hold. 
We use the product rule in \eqref{3.8} to write
\[
\begin{aligned}
 C_\sigma(\mathbf{x})
 &=\rho_\sigma(\mathbf{x})\divv\mathbf{u}(\mathbf{x})
   +\mathbf{u}(\mathbf{x})\cdot\nabla\rho_\sigma(\mathbf{x})
   -\divv((\rho\mathbf{u})_\sigma)(\mathbf{x})\\
 &=\rho_\sigma(\mathbf{x})\divv\mathbf{u}(\mathbf{x})
   +\int_{\mathbb R^2}
   [\mathbf{u}(\mathbf{x})-\mathbf{u}(\mathbf{x}-\mathbf{z})]
   \cdot\nabla j_\sigma(\mathbf{z})\,
   \rho(\mathbf{x}-\mathbf{z})\,\mathrm{d}\mathbf{z}.
\end{aligned}
\]
Since $j_\sigma$ is compactly supported, integration by parts gives $\int_{\mathbb R^2}\nabla j_\sigma(\mathbf{z})\,\mathrm{d}\mathbf{z}=\mathbf{0}$.
Adding and subtracting $\rho(\mathbf{x})$ in the integral, we obtain
\[
\begin{aligned}
 C_\sigma(\mathbf{x})
 &=\rho_\sigma(\mathbf{x})\divv\mathbf{u}(\mathbf{x})
   +\rho(\mathbf{x})\int_{\mathbb R^2}
   [\mathbf{u}(\mathbf{x})-\mathbf{u}(\mathbf{x}-\mathbf{z})]
   \cdot\nabla j_\sigma(\mathbf{z})\,\mathrm{d}\mathbf{z}
   +R_\sigma(\mathbf{x})\\
 &=\rho_\sigma(\mathbf{x})\divv\mathbf{u}(\mathbf{x})
   -\rho(\mathbf{x})\int_{\mathbb R^2}
   \mathbf{u}(\mathbf{x}-\mathbf{z})\cdot
   \nabla j_\sigma(\mathbf{z})\,\mathrm{d}\mathbf{z}
   +R_\sigma(\mathbf{x})\\
 &=\rho_\sigma(\mathbf{x})\divv\mathbf{u}(\mathbf{x})
   -\rho(\mathbf{x})\divv_{\mathbf{x}}\int_{\mathbb R^2}
   j_\sigma(\mathbf{x}-\mathbf{y})\mathbf{u}(\mathbf{y})
   \,\mathrm{d}\mathbf{y}+R_\sigma(\mathbf{x})\\
 &=\big[\rho_\sigma(\mathbf{x})\divv\mathbf{u}(\mathbf{x})
   -\rho(\mathbf{x})\divv\mathbf{u}_\sigma(\mathbf{x})\big]
   +R_\sigma(\mathbf{x}),
\end{aligned}
\]
where
\[
 R_\sigma(\mathbf{x})
 =\int_{\mathbb R^2}
 [\mathbf{u}(\mathbf{x})-\mathbf{u}(\mathbf{x}-\mathbf{z})]
 \cdot\nabla j_\sigma(\mathbf{z})\,
 [\rho(\mathbf{x}-\mathbf{z})-\rho(\mathbf{x})]
 \,\mathrm{d}\mathbf{z}.
\]

If $\mathbf{x}\in B_{R_0}$ and $|\mathbf{z}|<\sigma<R_0/2$, then $\mathbf{x}-\mathbf{z}\in B_{2R_0}$. 
Since $\divv\mathbf{u}_\sigma=j_\sigma*\divv\mathbf{u}$, \eqref{3.4} bounds both $|\divv\mathbf{u}|$ and $|\divv\mathbf{u}_\sigma|$ by $2M(t)$ in $B_{R_0}$. 
Consequently,
\[
 \|\rho_\sigma\divv\mathbf{u}-\rho\divv\mathbf{u}_\sigma\|_{L^1(B_{R_0})}
 \leq 2M(t)\|\rho_\sigma-\rho\|_{L^1(\mathbb R^2)}
 +\int_{B_{R_0}}\rho|\divv\mathbf{u}-\divv\mathbf{u}_\sigma|
 \,\mathrm{d}\mathbf{x}\longrightarrow0,
\]
where we used the convergence of $\rho_\sigma$ to $\rho$ in $L^1(\mathbb R^2)$ and applied the dominated convergence theorem to the last integral.

For $R_\sigma$, the radial symmetry of $j$ allows us to apply \eqref{3.3} directly to the scalar product. 
Indeed, for a.e. $(\mathbf{x},\mathbf{z})$ with $\mathbf{x}\in B_{R_0}$ and $0<|\mathbf{z}|<\sigma$, we have
\[
 \big|[\mathbf{u}(\mathbf{x})-\mathbf{u}(\mathbf{x}-\mathbf{z})]
 \cdot\nabla j_\sigma(\mathbf{z})\big|=|\nabla j_\sigma(\mathbf{z})|
 \left|[\mathbf{u}(\mathbf{x})-\mathbf{u}(\mathbf{x}-\mathbf{z})]
 \cdot\frac{\mathbf{z}}{|\mathbf{z}|}\right|
 \leq M(t)|\mathbf{z}|\,|\nabla j_\sigma(\mathbf{z})|.
\]
Thus, integrating in $\mathbf{x}$ and setting $\mathbf{z}=\sigma\mathbf{y}$, we obtain
\[
\begin{aligned}
 \|R_\sigma\|_{L^1(B_{R_0})}
 &\leq M(t)\int_{|\mathbf{z}|<\sigma}
 |\mathbf{z}|\,|\nabla j_\sigma(\mathbf{z})|\,
 \|\rho(\cdot-\mathbf{z})-\rho\|_{L^1(\mathbb R^2)}
 \,\mathrm{d}\mathbf{z}\\
 &=M(t)\int_{|\mathbf{y}|<1}
 |\mathbf{y}|\,|\nabla j(\mathbf{y})|\,
 \|\rho(\cdot-\sigma\mathbf{y})-\rho\|_{L^1(\mathbb R^2)}
 \,\mathrm{d}\mathbf{y}\\
 &\leq CM(t)\sup_{|\mathbf{z}|\leq\sigma}
 \|\rho(\cdot-\mathbf{z})-\rho\|_{L^1(\mathbb R^2)}
 \longrightarrow0\quad\text{as }\sigma\downarrow0.
\end{aligned}
\]
Here we used $\nabla j_\sigma(\sigma\mathbf{y})=\sigma^{-3}\nabla j(\mathbf{y})$ and the continuity of translations in $L^1(\mathbb R^2)$ for $\rho$ extended by zero.

The above estimates give, for a.e. $t\in(0,T)$,
\[
 \|C_\sigma(t)\|_{L^1(B_{R_0})}\longrightarrow0,\qquad
 \|C_\sigma(t)\|_{L^1(B_{R_0})}\leq CM(t)\|\rho(t)\|_{L^1(\mathbb R^2)},
\]
where $C$ is independent of $\sigma$ and $t$.
In view of \eqref{1.13} and \eqref{3.1}, the right-hand side is integrable over $(0,T)$.
Thus the dominated convergence theorem yields \eqref{3.9} and completes the proof.
\end{proof}

We now use the commutator estimate in Lemma \ref{l3.2} to propagate the local upper bound for the density and derive the pressure equation near $\mathbf{x}_*$.

\begin{lemma}\label{l3.3}
Assume \eqref{3.1} and $\mathcal A(T)\leq1$. Set $R_*=\frac14 R_0 e^{-C_u}$. Then the zero extension of $\rho$ satisfies
\begin{equation}\label{3.12}
 0\leq\rho(\mathbf{x},t)\leq \widehat\rho e^{2\mathcal A(t)}\quad\text{for a.e. }(\mathbf{x},t)\in B_{2R_*}\times(0,T).
\end{equation}
Moreover, the pressure equation holds in the following weak form
\begin{equation}\label{3.13}
 \int_0^T\!\!\int_{B_{R_*}}P(\rho)\big(\varphi_t+\mathbf{u}\cdot\nabla\varphi-(\gamma-1)\varphi\divv\mathbf{u}\big)
 \,\mathrm{d}\mathbf{x}\,\mathrm{d}t
 +\int_{B_{R_*}}P(\rho_0)\varphi(\mathbf{x},0)\,\mathrm{d}\mathbf{x}=0
\end{equation}
for all $\varphi\in C_c^\infty(B_{R_*}\times[0,T))$.
\end{lemma}

\begin{proof}
\textbf{Step 1.} \textit{A comparison function for the density.}
For a smooth solution, consider a particle path $\mathbf{X}(\tau)$ which remains in $\Omega\cap B_{R_0}$ for $0\leq\tau\leq t$.
The continuity equation \eqref{1.1}$_1$, together with \eqref{3.1} and \eqref{3.4}, gives
\[
 \rho(\mathbf{X}(t),t)=\rho_0(\mathbf{X}(0))
 \exp\left(-\int_0^t\divv\mathbf{u}(\mathbf{X}(\tau),\tau)
 \,\mathrm{d}\tau\right)\leq\widehat\rho e^{2\mathcal A(t)}=:B(t).
\]

For weak solutions, we compare $\rho_\sigma$ with $B(t)$.
Since $B$ depends only on $t$, we deduce from \eqref{3.8} that
\[
 \partial_t(\rho_\sigma-B)+\divv((\rho_\sigma-B)\mathbf{u})=C_\sigma-B'-B\divv\mathbf{u},
\]
where the choice of $B$ and \eqref{3.4} yield
\begin{equation}\label{3.14}
 B'+B\divv\mathbf{u}=B\big(2M(t)+\divv\mathbf{u}\big)\geq0.
\end{equation}
To keep the multiplier of $C_\sigma$ bounded, we consider the positive part
\[
 w_\sigma(\mathbf{x},t)=(\rho_\sigma(\mathbf{x},t)-B(t))_+,
 \qquad 0<\sigma<R_0/2.
\]
Since $R_0+\sigma<r_{\rm in}$, it follows from \eqref{3.10} that $\rho_\sigma(\cdot,0)=j_\sigma*\rho_0\leq\widehat\rho=B(0)$ and hence $w_\sigma(\cdot,0)=0$ in $B_{R_0}$.

It follows from \eqref{3.11} and the absolute continuity of $B$ that $\rho_\sigma-B\in W^{1,1}(B_{R_0}\times(0,T))$.
The chain rule for the positive part (see \cite[Chapter 9]{Brezis11}) then gives $w_\sigma\in W^{1,1}(B_{R_0}\times(0,T))$ and
\begin{equation}\label{3.15}
 \begin{aligned}
 \partial_t w_\sigma+\divv(w_\sigma\mathbf{u})
 &=\mathbf{1}_{\{\rho_\sigma>B\}}
 \big(\partial_t(\rho_\sigma-B)
 +\divv((\rho_\sigma-B)\mathbf{u})\big)\\
 &=\mathbf{1}_{\{\rho_\sigma>B\}}
 (C_\sigma-B'-B\divv\mathbf{u})
 \leq |C_\sigma|
 \quad \text{a.e. in } B_{R_0}\times(0,T).
 \end{aligned}
\end{equation}

\medskip
\noindent\textbf{Step 2.} \textit{Propagation of the local upper bound for the density.}
The estimate along particle paths in Step 1 requires that the paths remain in $\Omega\cap B_{R_0}$. 
We thus consider how fast a particle can approach $\mathbf{x}_*$.
For a smooth solution, it follows from \eqref{3.4} that
\[
 \frac{\mathrm{d}}{\mathrm{d}t}|\mathbf{X}(t)-\mathbf{x}_*|
 =\mathbf{u}(\mathbf{X}(t),t)\cdot
 \frac{\mathbf{X}(t)-\mathbf{x}_*}{|\mathbf{X}(t)-\mathbf{x}_*|}
 \geq -C_uM(t)|\mathbf{X}(t)-\mathbf{x}_*|
\]
as long as $\mathbf{X}(t)\in\Omega\cap B_{R_0}$.
This suggests choosing the shrinking radius
\[
 R(t)=R_0e^{-C_u\mathcal A(t)},\qquad R'(t)=-C_uM(t)R(t).
\]
With this choice, the relative distance is nondecreasing, owing to
\[
 \frac{\mathrm{d}}{\mathrm{d}t}
 \left(\frac{|\mathbf{X}(t)-\mathbf{x}_*|}{R(t)}\right)
 =\frac{1}{R(t)}
 \left(\frac{\mathrm{d}}{\mathrm{d}t}|\mathbf{X}(t)-\mathbf{x}_*|
 +C_uM(t)|\mathbf{X}(t)-\mathbf{x}_*|\right)\geq0.
\]
In particular, if $\mathbf{X}(t)\in B_{R(t)}$, the relative distance remains less than $1$ as we trace the particle backward.
Since $R(t)\leq R_0$, the backward trajectory cannot reach $\partial B_{R_0}$, and hence the estimate in Step 1 applies.

Motivated by this monotonicity, we introduce the time-dependent cutoff function
\[
 Z(\mathbf{x},t)=\zeta\left(\frac{r}{R(t)}\right), \qquad r=|\mathbf{x}-\mathbf{x}_*|,
\]
where $\zeta\in C^\infty([0,\infty))$ is nonincreasing, equal to one on $[0,1/2]$ and zero on $[1,\infty)$.
Thus $Z(\mathbf{X}(t),t)$ is nonincreasing along smooth particle paths. 
For weak solutions, a direct calculation using \eqref{3.4} and $\zeta'\leq0$ gives
\begin{equation}\label{3.16}
 \begin{aligned}
 Z_t+\mathbf{u}\cdot\nabla Z
 &=\frac{\zeta'(r/R(t))}{R(t)}
 \left(\mathbf{u}\cdot\frac{\mathbf{x}-\mathbf{x}_*}{r}
 -\frac{R'(t)}{R(t)}r\right)\\
 &=\frac{\zeta'(r/R(t))}{R(t)}
 \left(\mathbf{u}\cdot\frac{\mathbf{x}-\mathbf{x}_*}{r}
 +C_uM(t)r\right)\leq0
 \quad\text{a.e. in }B_{R_0}\times(0,T).
 \end{aligned}
\end{equation}

\begin{figure}[!htb]
\centering
\begin{tikzpicture}[scale=0.9,transform shape,>=stealth,
 font=\small,line cap=round,line join=round]
 \definecolor{cutInk}{RGB}{24,40,54}
 \definecolor{cutBlue}{RGB}{24,81,128}
 \definecolor{cutSky}{RGB}{68,161,214}
 \definecolor{cutPath}{RGB}{196,70,17}
 \definecolor{cutGray}{RGB}{86,96,107}
 \definecolor{cutLight}{RGB}{242,243,245}
 \color{cutInk}

 \def\cutWall{(-2.67,.179) .. controls (-.898,-.059667)
   and (.898,-.059667) .. (2.67,.179)}

 \foreach \panel/\tval/\rad/\distX/\zval in {
   0/0/2.42/.9196/{Z=1},
   1/{T/2}/1.060529/.797466/{0<Z<1},
   2/T/.464761/.691552/{Z=0}}
 {
  \begin{scope}[xshift={5.9*\panel cm}]
   \node at (0,2.94) {$t=\tval$};

   \begin{scope}
    \clip \cutWall -- (2.67,2.6) -- (-2.67,2.6) -- cycle;

    \ifnum\panel>0
     \fill[cutLight] (0,0) circle (2.42);
     \draw[cutGray!85,line width=.73pt,
       dash pattern=on 1.35pt off 2.35pt]
       (0,0) circle (2.42);
     \draw[cutBlue!65,->,line width=.78pt]
       (142:2.27) -- (142:{\rad+.14});
    \fi

    \fill[cutSky!10] (0,0) circle (\rad);
    \fill[cutSky!25] (0,0) circle ({\rad/2});
    \draw[cutBlue,line width=.83pt]
      (0,0) circle (\rad);
    \draw[cutBlue,line width=.76pt,
      dash pattern=on 3pt off 2.2pt]
      (0,0) circle ({\rad/2});
   \end{scope}

   \draw[cutInk!93,line width=.70pt] \cutWall;
   \draw[cutInk!55,line width=.5pt]
     (0,0) -- (0,\distX);
   \fill (0,0) circle (1.35pt)
     node[below=1pt] {$\mathbf{x}_*$};

   \ifnum\panel=0
    \node[cutBlue] at (-1.29,1.64) {$R_0$};
    \node[cutBlue] at (-.59,.48) {$R_0/2$};
    \node[anchor=east] at (-1.94,-.15) {$\partial\Omega$};
    \node at (2.23,1.92) {$\Omega$};
   \else
    \node[cutGray] at (-1.29,1.64) {$R_0$};
   \fi

   \ifnum\panel=1
    \draw[cutBlue,thin] (107:\rad) -- (-.45,1.52)
      node[above=1pt] {$R(t)$};
    \draw[cutBlue,thin] (26:{\rad/2}) -- (1.03,.49)
      node[right=-1pt] {$R(t)/2$};
   \fi

   \draw[cutPath,thin] (0,\distX) -- ++(.62,.49)
     node[right=-1pt] {$\mathbf{X}(\tval)$};
   \draw[draw=white,fill=cutPath,line width=.72pt]
     (0,\distX) circle (2.65pt);

   \node at (0,-.86) {$\zval$};
  \end{scope}
 }

 \draw[cutInk!55,semithick,->] (2.53,2.94) -- (3.37,2.94);
 \draw[cutInk!55,semithick,->] (8.43,2.94) -- (9.27,2.94);
\end{tikzpicture}
\caption{As $R(t)$ shrinks faster than
$|\mathbf{X}(t)-\mathbf{x}_*|$, the cutoff
$Z(\mathbf{X}(t),t)$ decreases from $1$ to $0$.}
\label{fig:cutoff}
\end{figure}
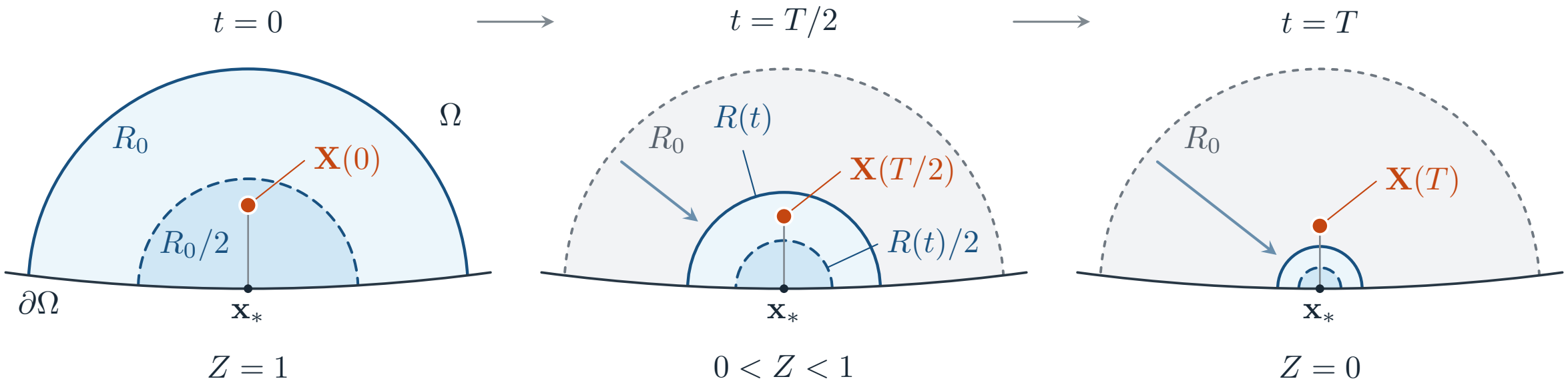

Since $Z$ is absolutely continuous in time with $|Z_t|\leq CM(t)$, so is the map $t\mapsto\int_{B_{R_0}}w_\sigma Z\,\mathrm{d}\mathbf{x}$.
Moreover, as illustrated in Figure~\ref{fig:cutoff}, $w_\sigma Z$ agrees with $w_\sigma$ on $B_{R(t)/2}$ and vanishes outside $B_{R(t)}$.
We may therefore estimate $w_\sigma$ on the shrinking ball $B_{R(t)/2}$ by integrating $w_\sigma Z$ over the fixed ball $B_{R_0}$.
Multiplying \eqref{3.15} by $Z$ and integrating by parts with $Z=0$ on $\partial B_{R_0}$, we obtain
\begin{equation}\label{3.17}
 \begin{aligned}
 \frac{\mathrm{d}}{\mathrm{d}t}
 \int_{B_{R_0}}w_\sigma Z\,\mathrm{d}\mathbf{x}
 &=\int_{B_{R_0}}\mathbf{1}_{\{\rho_\sigma>B\}}
 Z(C_\sigma-B'-B\divv\mathbf{u})\,\mathrm{d}\mathbf{x}+\int_{B_{R_0}}w_\sigma
 (Z_t+\mathbf{u}\cdot\nabla Z)\,\mathrm{d}\mathbf{x}\\
 &\leq\int_{B_{R_0}}|C_\sigma|\,\mathrm{d}\mathbf{x},
 \end{aligned}
\end{equation}
where $0\leq Z\leq1$ and, by our choices of $B(t)$ and $R(t)$ (see \eqref{3.14} and \eqref{3.16}),
\[
 B'+B\divv\mathbf{u}\geq0,\qquad Z_t+\mathbf{u}\cdot\nabla Z\leq0.
\]

Noting that $Z=1$ on $B_{2R_*}\times[0,T]$, we derive from $\mathcal A(T)\leq1$ that
\[
 \frac{R(t)}{2}\geq\frac{R_0}{2}e^{-C_u}=2R_*, \qquad 0\leq t\leq T.
\]
Recalling that $w_\sigma(\cdot,0)=0$ in $B_{R_0}$, we integrate \eqref{3.17} in time to obtain
\[
 \int_{B_{2R_*}}w_\sigma(\mathbf{x},t)\,\mathrm{d}\mathbf{x}
 \leq\int_{B_{R_0}}w_\sigma Z\,\mathrm{d}\mathbf{x}
 \leq\int_0^t\!\!\int_{B_{R_0}}|C_\sigma|
 \,\mathrm{d}\mathbf{x}\,\mathrm{d}\tau.
\]
It follows from \eqref{3.9} that $w_\sigma\to0$ in $L^1(B_{2R_*}\times(0,T))$.
On the other hand, since $|w_\sigma-(\rho-B)_+|\leq|\rho_\sigma-\rho|$, $w_\sigma\to(\rho-B)_+$ in the same space.
Consequently, $(\rho-B)_+=0$ a.e. in $B_{2R_*}\times(0,T)$, which proves \eqref{3.12}.

\medskip
\noindent\textbf{Step 3.} \textit{Derivation of the pressure equation.}
We now renormalize the extended continuity equation \eqref{3.2} with $P$.
For $\mathbf{x}\in B_{R_*}$ and $0<\sigma<R_*$, the inclusion $B_\sigma(\mathbf{x})\subset B_{2R_*}$ and \eqref{3.12} give
\[
 0\leq\rho_\sigma\leq\widehat\rho e^2,\qquad 0\leq P'(\rho_\sigma)\leq P'(\widehat\rho e^2)
 \quad\text{a.e. in }B_{R_*}\times(0,T).
\]

Since $\gamma>1$, we may extend $P$ to a $C^1$ function on $\mathbb R$ by setting $P(z)=a(z_+)^\gamma$.
Multiplying \eqref{3.8} by $P'(\rho_\sigma)$ and using the chain rule together with the identity $zP'(z)-P(z)=(\gamma-1)P(z)$, we obtain
\begin{equation}\label{3.18}
 \partial_t P(\rho_\sigma)+\divv(P(\rho_\sigma)\mathbf{u})+(\gamma-1)P(\rho_\sigma)\divv\mathbf{u}
 =P'(\rho_\sigma)C_\sigma.
\end{equation}
We integrate \eqref{3.18} by parts against $\varphi\in C_c^\infty(B_{R_*}\times[0,T))$.
The uniform bound on $P'(\rho_\sigma)$ and \eqref{3.9} imply
\[
 P'(\rho_\sigma)C_\sigma\longrightarrow0 \quad\text{in }L^1(B_{R_*}\times(0,T)).
\]
Moreover, by \eqref{3.4} and the local boundedness of $\rho_\sigma$,
\[
 P(\rho_\sigma)(1+|\mathbf{u}|+|\divv\mathbf{u}|)\leq C(1+M(t)).
\]
Since $P(\rho_\sigma)\to P(\rho)$ a.e. in $B_{R_*}\times(0,T)$ as $\sigma\downarrow0$, we may pass
to the limit in the remaining space-time integrals by the dominated convergence theorem.

As for the initial term, it follows from \eqref{3.10} and the local upper bound on $\rho_0$ that
\[
 \begin{aligned}
 \|P(\rho_\sigma(\cdot,0))-P(\rho_0)\|_{L^1(B_{R_*})}
 =\|P(j_\sigma*\rho_0)-P(\rho_0)\|_{L^1(B_{R_*})}\leq P'(\widehat\rho)
 \|j_\sigma*\rho_0-\rho_0\|_{L^1(\mathbb R^2)}
 \longrightarrow0.
 \end{aligned}
\]
Letting $\sigma\downarrow0$ yields \eqref{3.13} and completes the proof.
\end{proof}

%%%%%%%%%%%%%%%%%%%%%%%%%%%%%%%%%%%%%%%%%%%%%%%%%%%%%%%%%%%%%%%%%%%%%%%%%%%%%%%%
\section{A local estimate for the initial pressure}\label{sec4}

In this section, we derive an integral estimate for the initial pressure near $\mathbf{x}_*$.
For a fixed spatial test field $\boldsymbol\phi$ supported near $\mathbf{x}_*$, the pressure term in the weak momentum equation
\eqref{1.15} involves the integral $\int_\Omega P(\rho)\divv\boldsymbol\phi\,\mathrm{d}\mathbf{x}$.
Taking $\divv\boldsymbol\phi$ as the spatial test function in \eqref{3.13}, we can relate this integral to its initial value.
Our first task is therefore to construct a test field $\boldsymbol\phi$ adapted to the jump in the initial pressure.

\subsection{Construction of the test function}\label{sec4-1}

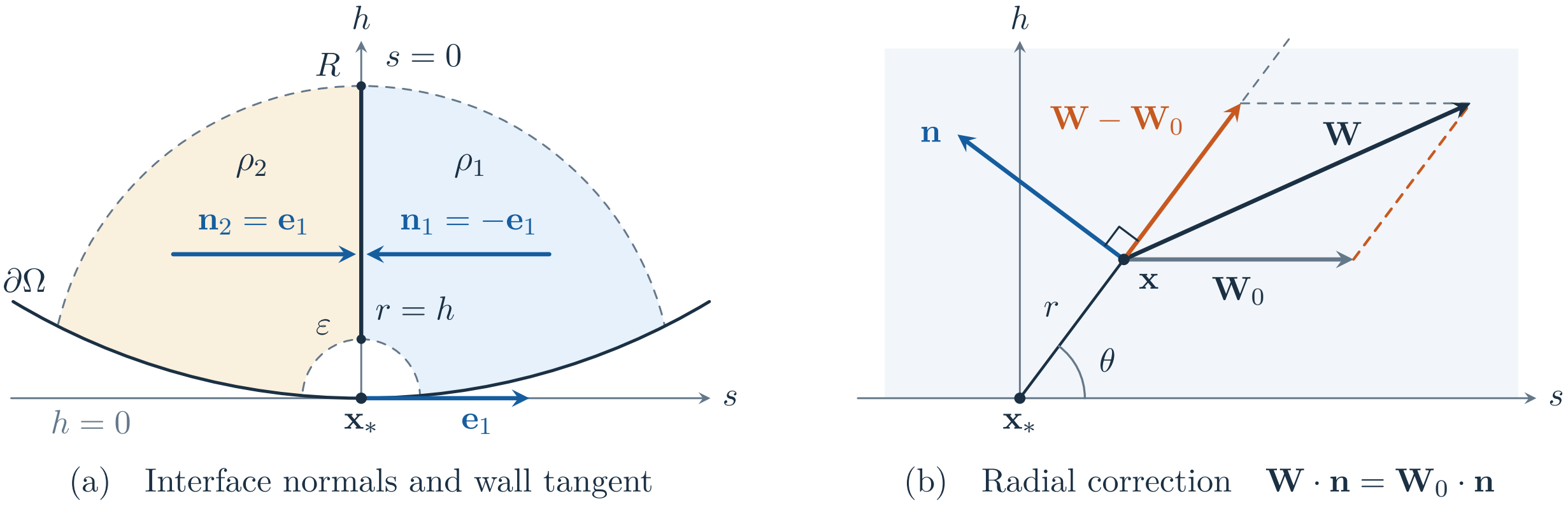
\begin{figure}[!htb]
\centering
\definecolor{fluxInk}{RGB}{27,48,67}
\definecolor{fluxAxis}{RGB}{101,120,137}
\definecolor{fluxNormal}{RGB}{21,93,159}
\definecolor{fluxOrange}{RGB}{199,89,32}
\definecolor{fluxLightblue}{RGB}{230,241,252}
\definecolor{fluxLightsand}{RGB}{250,240,222}
\definecolor{fluxLightgrey}{RGB}{242,246,250}
\begin{tikzpicture}[scale=0.90,transform shape,>=stealth,
 font=\normalsize,line cap=round,line join=round]
\color{fluxInk}
\useasboundingbox (-4.24,-1.27) rectangle (13.96,4.67);
\begin{scope}
 \coordinate (O) at (0,0);
 \begin{scope}
  \clip (0,7.8) circle (7.8);
  \fill[fluxLightsand] (O)--(-3.6,0) arc (180:90:3.6)--cycle;
  \fill[fluxLightblue] (O)--(3.6,0) arc (0:90:3.6)--cycle;
  \fill[white] (O) circle (.68);
  \draw[draw=fluxAxis,line width=.55pt,dash pattern=on 2.5pt off 2.5pt] (O) circle (3.6) (O) circle (.68);
 \end{scope}
 \draw[draw=fluxAxis,->,line width=.55pt] (-4.04,0)--(4.03,0) node[right] {$s$};
 \draw[draw=fluxAxis,->,line width=.55pt] (O)--(0,4.12) node[above] {$h$};
 \draw[fluxInk,line width=.93pt] (O) arc (-90:-121:7.8) (O) arc (-90:-59:7.8);
 \node[anchor=east] at (-3.50,1.36) {$\partial\Omega$};
 \node[text=fluxAxis] at (-3.12,-.27) {$h=0$};
 \draw[fluxInk,line width=1.2pt] (0,.68)--(0,3.6);
 \fill[fluxInk] (0,.68) circle (1.55pt) node[left=6pt,yshift=4pt] {$\varepsilon$}
 (0,3.6) circle (1.55pt) node[left=3pt,yshift=7.1pt] {$R$};
 \node[anchor=west] at (.14,3.95) {$s=0$};
 \node at (-1.26,2.68) {\large$\rho_2$};
 \node at ( 1.26,2.68) {\large$\rho_1$};
 \draw[draw=fluxNormal,->,line width=1.25pt] (-2.17,1.66)--(-.06,1.66) node[pos=.44,above=2.2pt,text=fluxNormal] {$\mathbf{n}_2=\mathbf{e}_1$};
 \draw[draw=fluxNormal,->,line width=1.25pt] ( 2.17,1.66)--( .06,1.66) node[pos=.44,above=2.2pt,text=fluxNormal] {$\mathbf{n}_1=-\mathbf{e}_1$};
 \node[anchor=west,inner sep=1pt] at (.12,1.04) {$r=h$};
 \draw[draw=fluxNormal,->,line width=1.25pt] (O)--(1.94,0) node[pos=.69,below=1pt,text=fluxNormal] {$\mathbf{e}_1$};
 \fill[fluxInk] (O) circle (1.85pt) node[below=1.4pt] {$\mathbf{x}_*$};
 \node at (0,-.98) {\textup{(a)}\quad Interface normals and wall tangent};
\end{scope}
\begin{scope}[xshift=7.60cm]
 \coordinate (O) at (0,0);
 \coordinate (X) at (1.2,1.6);
 \coordinate (V) at (3.85,1.6);
 \coordinate (B) at (2.55,3.4);
 \coordinate (W) at (5.2,3.4);
 \coordinate (N) at (-.72,3.04);
 \fill[fluxLightgrey] (-1.56,0) rectangle (5.75,4.03);
 \draw[draw=fluxAxis,->,line width=.55pt](-1.87,0)--(5.96,0) node[right] {$s$};
 \draw[draw=fluxAxis,->,line width=.55pt](O)--(0,4.12) node[above] {$h$};
 \draw[draw=fluxAxis,line width=.55pt,dash pattern=on 2.5pt off 2.5pt] (O)--(3.15,4.2);
 \draw[fluxInk,line width=.82pt] (O)--(X) node[midway,above left=0pt] {$r$};
 \draw[fluxAxis,line width=.62pt] (.75,0) arc (0:53.130102:.75);
 \node at (1.01,.44) {$\theta$};
 \fill[fluxInk] (O) circle (1.85pt) node[below=1.4pt] {$\mathbf{x}_*$};
 \draw[draw=fluxAxis,line width=.55pt,dash pattern=on 2.5pt off 2.5pt] (B)--(W);
 \draw[fluxOrange,line width=.8pt,dash pattern=on 2.8pt off 2.5pt] (V)--(W);
 \draw[->,line width=1.25pt,draw=fluxAxis] (X)--(V) node[midway,below=1.5pt] {$\mathbf{W}_0$};
 \draw[->,line width=1.25pt,draw=fluxInk] (X)--(W) node[pos=.63,above=1pt] {$\mathbf{W}$};
 \draw[draw=fluxNormal,->,line width=1.25pt] (X)--(N) node[left=1pt,text=fluxNormal] {$\mathbf{n}$};
 \draw[->,line width=1.25pt,draw=fluxOrange] (X)--(B) node[pos=.68,above left=2pt,text=fluxOrange] {$\mathbf{W}-\mathbf{W}_0$};
 \draw[fluxInk,line width=.6pt] (.984,1.762)--(1.146,1.978)--(1.362,1.816);
 \fill[fluxInk] (X) circle (1.88pt) node[below right=1pt] {$\mathbf{x}$};
 \node at (2.07,-.98) {\textup{(b)}\quad Radial correction\quad $\mathbf{W}\cdot\mathbf{n}=\mathbf{W}_0\cdot\mathbf{n}$};
\end{scope}
\end{tikzpicture}
\caption[Interface normals and radial correction]{(a) Both outward normals along the diameter are tangent to
$\partial\Omega$ at $\mathbf{x}_*$. (b) The radial correction $\mathbf{W}-\mathbf{W}_0$
has zero flux across the ray with unit normal $\mathbf{n}$.}
\label{fig:flux}
\end{figure}

To guide the construction of $\boldsymbol\phi$, we first examine how a jump across the diameter $s=0$ enters the initial pressure integral.
In the local coordinates $(s,h)$ defined in \eqref{1.12}, suppose that $\rho_0=\rho_1$ for $s>0$ and $\rho_0=\rho_2$ for $s<0$ in
$\Omega\cap B_{R_*}$, where $R_*$ is given in Lemma \ref{l3.3}.
As shown in Figure~\ref{fig:flux}(a), the unit tangent $\mathbf e_1$ to $\partial\Omega$ at $\mathbf{x}_*$ is normal to the interface
and points from the left half-disk to the right.

Let $0<4\varepsilon<R<R_*<1$ and let $\boldsymbol\phi$ be a smooth vector field supported in $\{\varepsilon\leq r\leq R\}$ and vanishing on $\partial\Omega$. 
Integrating by parts in the two half-disks, we are left with the contributions along the diameter, where $r=h$.
Thus
\begin{equation}\label{4.1}
 \int_\Omega P(\rho_0)\divv\boldsymbol\phi\,\mathrm{d}\mathbf{x}=\int_\varepsilon^R
 \big(P(\rho_1)\mathbf n_1+P(\rho_2)\mathbf n_2\big)\cdot\boldsymbol\phi(0,h)\,\mathrm{d}h=\big(P(\rho_2)-P(\rho_1)\big)\int_\varepsilon^R\phi^1(0,h)\,\mathrm{d}h,
\end{equation}
where $\mathbf n_1=-\mathbf e_1$ and $\mathbf n_2=\mathbf e_1$ are the outward normals to the right and left half-disks, respectively.
To amplify the contribution of pressure jump in \eqref{4.1}, we seek a test field whose flux across the diameter tends to $+\infty$ as $\varepsilon\downarrow0$ with $R$ fixed.

\medskip
\noindent\textit{The critical singularity on the diameter.}
We first examine how the singularity of $\boldsymbol\phi$ near $\mathbf{x}_*$ affects the convective term in \eqref{1.15}.
Under the assumptions of Lemma~\ref{l3.3}, the density bound \eqref{3.12} and the Hardy inequality \eqref{2.2} yield, for a.e. $t\in(0,T)$,
\begin{equation}\label{4.2}
 \int_\Omega\rho|\mathbf u|^2|\nabla\boldsymbol\phi|\,\mathrm{d}\mathbf{x}
 \leq C\|r^2\nabla\boldsymbol\phi\|_{L^\infty}
 \int_\Omega\frac{|\mathbf u|^2}{r^2}\,\mathrm{d}\mathbf{x}
 \leq C\|r^2\nabla\boldsymbol\phi\|_{L^\infty}\|\nabla\mathbf u\|_{L^2}^2.
\end{equation}
Thus the convective term remains uniformly bounded in both radii provided that $|\nabla\boldsymbol\phi|\leq Cr^{-2}$.
Since $\phi^1(0,R)=0$, integrating this bound along the diameter gives
\[
 |\phi^1(0,h)|\leq\int_h^R|\partial_h\phi^1(0,\tau)|\,\mathrm{d}\tau
 \leq C\int_h^R\frac{1}{\tau^2}\,\mathrm{d}\tau
 =C\left(\frac1h-\frac1R\right),\qquad \varepsilon<h<R .
\]
This estimate shows that the profile $1/h$ yields the largest possible order of growth of the flux under the above gradient bound. 
Our aim is to construct $\boldsymbol\phi$ satisfying
\begin{equation}\label{4.3}
 \|r^2\nabla\boldsymbol\phi\|_{L^\infty}\leq C,\qquad
 \int_\varepsilon^R\phi^1(0,h)\,\mathrm{d}h
 =\log\frac R\varepsilon+O(1),
\end{equation}
uniformly in $\varepsilon$ and $R$.

\medskip
\noindent\textit{A first test field in the half-plane.}
For the moment, we replace the circle by its tangent line $h=0$ at $\mathbf{x}_*$ and leave aside the radial cutoffs.
The gradient bound $|\nabla\boldsymbol\phi|\leq Cr^{-2}$ in \eqref{4.3} suggests extending the profile $1/h$ from the diameter along semicircles centered at $\mathbf{x}_*$.
As illustrated in Figure~\ref{fig:flux}(a), the semicircle through $(s,h)$ meets the diameter at $(0,r)$, where the profile takes the value $1/r$. 
The resulting extension is singular only at $\mathbf{x}_*$ and satisfies $|\nabla(1/r)|=r^{-2}$.

The field $\mathbf e_1/r$ has the desired normal component on the diameter but does not vanish on $h=0$.
To meet the zero boundary condition in \eqref{1.15} while preserving this component, we seek an angular factor
that vanishes at $\theta=0,\pi$ and equals one at $\theta=\pi/2$.
The choice $\sin\theta=h/r$ gives
\begin{equation}\label{4.4}
 \mathbf{W}_0=\frac{\sin\theta}{r}\mathbf e_1=\frac{h}{r^2}\mathbf e_1.
\end{equation}
Then $W_0^1(0,h)=1/h$ for $h>0$ and $\mathbf{W}_0(s,0)=\mathbf0$ for $s\ne0$.
Moreover, 
\[
 |\nabla\mathbf{W}_0|^2=\left|\partial_r\left(\frac{\sin\theta}{r}\right)\right|^2+\frac{1}{r^2}\left|\partial_\theta\left(\frac{\sin\theta}{r}\right)\right|^2
 =\frac{\sin^2\theta+\cos^2\theta}{r^4}=\frac1{r^4}.
\]

We next examine the viscous term in \eqref{1.15}, where $\mathbf u$ is paired with $\mathcal L\boldsymbol\phi$ after integration by parts. 
Since $\log r$ is harmonic in two dimensions for $r>0$ and $h/r^2=\partial_h\log r$, it follows from \eqref{4.4} that
\[
 \Delta\mathbf{W}_0=\Delta\left(\frac{h}{r^2}\right)\mathbf e_1
 =(\partial_h\Delta\log r)\mathbf e_1=\mathbf0.
\]
Setting $H=sh/r^4$ and using \eqref{1.2}, we obtain
\begin{equation}\label{4.5}
 \divv\mathbf{W}_0=\partial_s\left(\frac h{r^2}\right)=-2H=-\frac{\sin(2\theta)}{r^2},\qquad
 \mathcal L\mathbf{W}_0=(\mu+\lambda)\nabla\divv\mathbf{W}_0=-2(\mu+\lambda)\nabla H.
\end{equation}
A direct estimate using
$|\nabla H|\leq Cr^{-3}$ and \eqref{3.4} gives 
\[
 \int_{\Omega\cap\{\varepsilon<r<R\}}|\mathbf u\cdot\mathcal L\mathbf{W}_0|\,\mathrm{d}\mathbf{x}
 \leq CM(t)\int_\varepsilon^R r\cdot r^{-3}r\,\mathrm{d}r=CM(t)\log\frac R\varepsilon .
\]
This bound is of the same logarithmic order as the flux in \eqref{4.3}, so the contribution of the pressure jump cannot be isolated by the above estimate.

\medskip
\noindent\textit{A divergence-free radial correction.}
We therefore seek to remove the logarithmic contribution of the viscous term while preserving the flux across the diameter. 
A natural way to achieve this is to correct $\mathbf{W}_0$ so that the resulting field $\mathbf{W}$ satisfies $\mathcal L\mathbf{W}=\mathbf0$ away from $\mathbf{x}_*$.

Recall from \eqref{1.12} that $\mathbf y=\mathbf x-\mathbf{x}_*=(s,h)^\top$.
As illustrated in Figure~\ref{fig:flux}(b), a field of the form $G\mathbf y$ is tangent to each ray from $\mathbf{x}_*$.
In particular, for any smooth scalar function $G$,
\[
 \left.(\mathbf{W}_0+G\mathbf y)\cdot\mathbf e_1\right|_{s=0}=W_0^1(0,h)=\frac1h,\qquad h>0.
\]
To preserve the divergence in \eqref{4.5} as well, we require that $G\mathbf y$ be divergence-free. 
Indeed,
\begin{equation}\label{4.6}
 \divv(G\mathbf y)=G\divv\mathbf y+\mathbf y\cdot\nabla G=2G+\mathbf y\cdot\nabla G.
\end{equation}
We choose $G$ homogeneous of degree $-2$, so that $\mathbf y\cdot\nabla G=-2G$ by Euler's identity, as required.
Then $G\mathbf y$ is homogeneous of degree $-1$ like $\mathbf W_0$, and
\[
 \mathcal L(G\mathbf y)=\mu\Delta(G\mathbf y)=\mu\big(\mathbf y\Delta G+2\nabla G\big).
\]

Noting that $\mathcal L\mathbf W_0=-2(\mu+\lambda)\nabla H$ is a gradient, it is natural to seek a harmonic $G$ so that only the term $2\mu\nabla G$ remains.
This suggests taking $G$ proportional to $H$.
Indeed, the function $H=sh/r^4$ has the required homogeneity of degree $-2$ and is harmonic for $r>0$, due to $H=-\frac12\partial_s(h/r^2)$.
Hence
\[
 \divv(H\mathbf y)=0,\qquad \mathcal L(H\mathbf y)=2\mu\nabla H.
\]
We therefore set
\begin{equation}\label{4.7}
 \mathbf{W}=\mathbf{W}_0+\frac{\mu+\lambda}{\mu}H\mathbf y
 =\frac h{r^2}\left(\mathbf e_1+\frac{\mu+\lambda}{\mu}
 \frac{s\mathbf y}{r^2}\right).
\end{equation}
The two terms involving $\nabla H$ cancel, yielding
\begin{equation}\label{4.8}
 \divv\mathbf{W}=-\frac{\sin(2\theta)}{r^2},\qquad \mathcal L\mathbf{W}=\mathbf0\qquad\text{for }r>0.
\end{equation}
Since $H$ vanishes on both the diameter and the tangent line away from $\mathbf{x}_*$, $\mathbf{W}$ agrees with $\mathbf{W}_0$ there.
The above construction recovers, up to normalization, the tangential column of the Poisson kernel for the Lam\'e system
in the half-plane $h>0$ (see \cite[(5.9)--(5.10)]{MMMM14} and \eqref{A.2} in Appendix \ref{app}).

\medskip
\noindent\textit{The test field on the disk.}
We now return to the circular boundary of $\Omega$.
Recall that the factor $h$ in \eqref{4.7} ensures that $\mathbf{W}$ vanishes on the tangent line $h=0$.
To impose the same condition on the circle, we observe that
\[
 s^2+(h-1)^2=1\quad\Longleftrightarrow\quad h-\frac{r^2}{2}=0.
\]
This suggests replacing $h$ in the numerator of $h/r^2$ by $h-r^2/2$. We thus set
\begin{equation}\label{4.9}
 \boldsymbol{\Phi}=\left(\frac h{r^2}-\frac12\right)
 \left(\mathbf e_1+\frac{\mu+\lambda}{\mu}\frac{s\mathbf y}{r^2}\right)
 =\mathbf{W}-\frac12\mathbf e_1
 -\frac{\mu+\lambda}{2\mu}\frac{s\mathbf y}{r^2}.
\end{equation}
The correction $\boldsymbol{\Phi}-\mathbf{W}$ is homogeneous of degree zero, so its second derivatives are of order at most $r^{-2}$. 
Since $s/r^2$ is homogeneous of degree $-1$, it follows from \eqref{4.6} and Euler's identity that
\[
 \divv\left(\frac{s}{r^2}\mathbf y\right)
 =2\frac{s}{r^2}
 +\mathbf y\cdot\nabla\left(\frac{s}{r^2}\right)
 =\frac{s}{r^2}.
\]
Together with \eqref{4.8}, this yields
\begin{equation}\label{4.10}
 \divv\boldsymbol{\Phi}
 =-\frac{\sin(2\theta)}{r^2}-\frac{(\mu+\lambda)s}{2\mu r^2},
 \qquad
 |\mathcal L\boldsymbol{\Phi}|
 =|\mathcal L(\boldsymbol{\Phi}-\mathbf{W})|\leq Cr^{-2}.
\end{equation}
Using $|s|\leq r$ and \eqref{3.4} in \eqref{4.10}, we obtain
\[
 |\divv\boldsymbol\Phi-\divv\mathbf W|\leq\frac Cr,
 \qquad
 |\mathbf u\cdot\mathcal L\boldsymbol\Phi|\leq\frac{CM(t)}r.
\]
Integrating in polar coordinates gives an $O(R)$ bound for each term, uniformly in $\varepsilon$.

It remains to cut off $\boldsymbol{\Phi}$ near $\mathbf{x}_*$ and outside $B_R$. 
We use the smooth nonincreasing function $\zeta$ from the proof of Lemma \ref{l3.3}, with $\zeta=1$ on $[0,1/2]$ and $\zeta=0$ on $[1,\infty)$. Set
\begin{equation}\label{4.11}
 \chi(r)=\zeta(\varepsilon/r)\zeta(r/R),\qquad
 \boldsymbol\phi=\chi(r)\boldsymbol{\Phi}\quad\text{for }r>0,
 \qquad \boldsymbol\phi(\mathbf{x}_*)=\mathbf0.
\end{equation}
Since $R<R_*$, we have $\operatorname{supp}\boldsymbol\phi\subset\{\varepsilon\leq r\leq R\}\Subset B_{R_*}$  and $\boldsymbol\phi$ agrees with $\boldsymbol{\Phi}$ on $\{2\varepsilon\leq r\leq R/2\}$.

We now return to the flux across the diameter in \eqref{4.3}.
Since $r=h$ there, \eqref{4.9} and \eqref{4.11} give
\[
 \int_\varepsilon^R\phi^1(0,h)\,\mathrm{d}h
 =\int_\varepsilon^R\chi(h)\left(\frac1h-\frac12\right)
 \,\mathrm{d}h
 =\log\frac R\varepsilon+O(1).
\]
For the jump across the diameter, we thus obtain from \eqref{4.1} that
\begin{equation}\label{4.12}
 \int_\Omega P(\rho_0)\divv\boldsymbol\phi\,\mathrm{d}\mathbf{x}
 =\big(P(\rho_2)-P(\rho_1)\big)\log\frac R\varepsilon+O(1).
\end{equation}

The following lemma establishes the gradient bound in \eqref{4.3} and controls the errors due to the curvature of the boundary and the two cutoffs.

\begin{lemma}\label{l4.1}
Let $0<4\varepsilon<R<R_*<1$, where $R_*$ is as in Lemma~\ref{l3.3}, and let $\boldsymbol\phi$ be given by \eqref{4.11}. 
Then $\boldsymbol\phi\in C_c^\infty(B_{R_*})$ with support in $\{\varepsilon\leq r\leq R\}$ satisfies
\[
 \boldsymbol\phi=\mathbf0\quad\text{on }\partial\Omega,\qquad \int_\Omega\divv\boldsymbol\phi\,\mathrm{d}\mathbf{x}=0.
\]
For $\varepsilon<r<R$, we have
\begin{equation}\label{4.13}
 |\boldsymbol\phi|+r|\nabla\boldsymbol\phi|+r^2|\nabla^2\boldsymbol\phi|\leq \frac Cr.
\end{equation}
Moreover,
\begin{equation}\label{4.14}
 \int_{\Omega\cap\{\varepsilon<r<R\}}
 \left|\divv\boldsymbol\phi+\frac{\sin(2\theta)}{r^2}\right|\,\mathrm{d}\mathbf{x}\leq C,
 \qquad
 \int_\Omega r|\mathcal L\boldsymbol\phi|\,\mathrm{d}\mathbf{x}\leq C.
\end{equation}
Here $C$ depends only on $\mu$, $\lambda$, and $\zeta$.
\end{lemma}

\begin{proof}
The smoothness, support and boundary value of $\boldsymbol\phi$ are immediate from \eqref{4.9} and \eqref{4.11}. 
The zero mean of $\divv\boldsymbol\phi$ follows from the divergence theorem.

By \eqref{4.9}, $\mathbf{W}$ and $\boldsymbol{\Phi}-\mathbf{W}$ are homogeneous of degrees $-1$ and $0$, respectively.
Using this homogeneity and differentiating the cutoff in \eqref{4.11}, we obtain, for $\varepsilon<r<R<1$,
\[
 |\boldsymbol{\Phi}|+r|\nabla\boldsymbol{\Phi}|+r^2|\nabla^2\boldsymbol{\Phi}|\leq \frac Cr,\qquad
 r|\chi'|+r^2|\chi''|\leq C.
\]
Applying the product rule to $\boldsymbol\phi=\chi\boldsymbol{\Phi}$ now gives \eqref{4.13}.

On $2\varepsilon\leq r\leq R/2$, we have $\boldsymbol\phi=\boldsymbol{\Phi}$.
Combining \eqref{4.10} in this region with \eqref{4.13} on the two remaining annuli, we obtain
\[
 \left|\divv\boldsymbol\phi+\frac{\sin(2\theta)}{r^2}\right|+r|\mathcal L\boldsymbol\phi|
 \leq\begin{cases}
 Cr^{-1},&2\varepsilon\leq r\leq R/2,\\ Cr^{-2},&\varepsilon<r<2\varepsilon\ \text{or}\ R/2<r<R .
 \end{cases}
\]
Integrating in polar coordinates, we bound the sum of the two integrals in \eqref{4.14} by
\[
 C\left(\int_{2\varepsilon}^{R/2}\mathrm{d}r+\int_\varepsilon^{2\varepsilon}\frac{\mathrm{d}r}{r}
 +\int_{R/2}^R\frac{\mathrm{d}r}{r}\right)\leq C(R+\log 2)\leq C,
\]
due to $R<R_*<1$. This completes the proof.
\end{proof}

\subsection{An estimate for the initial pressure integral}

For a jump across the diameter, \eqref{4.12} shows that the initial pressure integral grows logarithmically as $\varepsilon\downarrow0$.
We now estimate the same integral under the local assumptions \eqref{3.1}.

For $\boldsymbol\phi$ given by \eqref{4.11}, set
\[
 J_0=\int_\Omega P(\rho_0)\divv\boldsymbol\phi\,\mathrm{d}\mathbf{x}.
\]
By the local upper bound on $\rho_0$ in \eqref{3.1} and the first estimate in \eqref{4.14},
\begin{equation}\label{4.15}
 J_0=-\int_{\Omega\cap\{\varepsilon<r<R\}} P(\rho_0)\frac{\sin(2\theta)}{r^2}\,\mathrm{d}\mathbf{x}+O(1),
\end{equation}
where the error is bounded uniformly in $\varepsilon$ and $R$.

We next combine \eqref{1.15} and \eqref{3.13} to estimate the growth of $J_0$ as $\varepsilon\downarrow0$.

\begin{lemma}\label{l4.2}
Let $(\rho,\mathbf{u})\in\mathcal S_{T_0}(\rho_0,\mathbf{u}_0)$ satisfy \eqref{3.1} and $\mathcal A(T)\leq1$.
For $0<4\varepsilon<R<R_*<1$, with $R_*$ as in Lemma \ref{l3.3}, we have
\begin{equation}\label{4.16}
 T|J_0|\leq C\left(T\log\frac R\varepsilon+1+\frac{R^2}{T}\right)\mathcal A(T)+C\int_0^T\|\nabla\mathbf{u}(t)\|_{L^2}^2\,\mathrm{d}t,
\end{equation}
where $C$ is independent of $\varepsilon$, $R$, and $T$.
\end{lemma}

\begin{proof}
To retain the initial pressure term in \eqref{3.13} and eliminate the initial momentum term in \eqref{1.15},
we use a time cutoff which is constant near $t=0$ and its derivative, respectively.

Let $\xi\in C^\infty([0,\infty))$ be a nonincreasing function such that $\xi=1$ on $[0,1/2]$ and $\xi=0$ on $[3/4,\infty)$.
Set $\xi_T(t)=T\xi(t/T)$. Then
\begin{equation}\label{4.17}
 \xi_T(0)=T,\qquad \xi_T'(0)=0,\qquad
 0\leq\xi_T\leq T,\qquad
 |\xi_T'|+T|\xi_T''|\leq C.
\end{equation}
Since $\divv\boldsymbol\phi\in C_c^\infty(B_{R_*})$ by Lemma \ref{l4.1}, we may take $\varphi=\xi_T\divv\boldsymbol\phi$ in \eqref{3.13}.
Recalling the zero extensions of $\rho$ and $\rho_0$, the initial term becomes $TJ_0$, while the time derivative of $\varphi$ gives
\[
 \int_0^T\!\!\int_\Omega P(\rho)\partial_t\varphi\,\mathrm{d}\mathbf{x}\,\mathrm{d}t=\int_0^T\!\!\int_\Omega\xi_T'P(\rho)\divv\boldsymbol\phi\,\mathrm{d}\mathbf{x}\,\mathrm{d}t.
\]
To cancel this integral with the pressure term in \eqref{1.15}, we take $\boldsymbol\psi=-\xi_T'\boldsymbol\phi$, where
$\boldsymbol\phi$ is the spatial test field constructed in \eqref{4.11}. 
With this choice,
\[
 \partial_t\varphi+\divv\boldsymbol\psi=0,\qquad\boldsymbol\psi(\cdot,0)=\mathbf0.
\]
For the viscous term, we integrate by parts to obtain
\[
 \int_\Omega\big(\mu\nabla\mathbf{u}:\nabla\boldsymbol\phi+(\mu+\lambda)\divv\mathbf{u}\divv\boldsymbol\phi\big)\,\mathrm{d}\mathbf{x}
 =-\int_\Omega\mathbf{u}\cdot\mathcal L\boldsymbol\phi\,\mathrm{d}\mathbf{x}.
\]
Adding \eqref{1.15} and \eqref{3.13} with the above test functions, we thus arrive at
\begin{equation}\label{4.18}
 \begin{aligned}
 TJ_0&=\int_0^T\!\!\int_\Omega
 \big(\xi_T''\rho\mathbf{u}\cdot\boldsymbol\phi+\xi_T'\mathbf{u}\cdot\mathcal L\boldsymbol\phi
 +\xi_T'\rho\mathbf{u}\otimes\mathbf{u}:\nabla\boldsymbol\phi\big)\,\mathrm{d}\mathbf{x}\,\mathrm{d}t\\
 &\quad+\int_0^T\!\!\int_\Omega\xi_T P(\rho)
 \big((\gamma-1)\divv\mathbf{u}\,\divv\boldsymbol\phi-\mathbf{u}\cdot\nabla\divv\boldsymbol\phi\big)\,\mathrm{d}\mathbf{x}\,\mathrm{d}t .
 \end{aligned}
\end{equation}

We now estimate the two integrals on the right of \eqref{4.18}.
For the two terms linear in $\mathbf{u}$, the factor $r$ in \eqref{3.4} compensates for the singularity
of $\boldsymbol\phi$ and provides precisely the weight in
\eqref{4.14}. Thus, by \eqref{3.12} and \eqref{4.13},
\[
 \int_\Omega\rho|\mathbf{u}\cdot\boldsymbol\phi|\,\mathrm{d}\mathbf{x}
 \leq CM(t)\int_{\Omega\cap B_R}r|\boldsymbol\phi|\,\mathrm{d}\mathbf{x}
 \leq CR^2M(t),\qquad
 \int_\Omega|\mathbf{u}\cdot\mathcal L\boldsymbol\phi|\,\mathrm{d}\mathbf{x}
 \leq CM(t)\int_\Omega r|\mathcal L\boldsymbol\phi|\,\mathrm{d}\mathbf{x}
 \leq CM(t).
\]
To avoid squaring $M(t)$ in the convective term, we use \eqref{4.2} together with $r^2|\nabla\boldsymbol\phi|\leq C$ to obtain
\[
 \int_\Omega\rho|\mathbf{u}|^2|\nabla\boldsymbol\phi|\,\mathrm{d}\mathbf{x}\leq C\|\nabla\mathbf{u}\|_{L^2}^2.
\]
Integrating in time and using \eqref{4.17}, we conclude that the first integral on the right of \eqref{4.18} is bounded in absolute value by
\[
 C\left(1+\frac{R^2}{T}\right)\mathcal A(T)+C\int_0^T\|\nabla\mathbf{u}(t)\|_{L^2}^2\,\mathrm{d}t,
\]
independently of $\varepsilon$.

It remains to estimate the pressure terms in \eqref{4.18}.
Indeed, by \eqref{4.13},
\[
 |\divv\mathbf{u}\,\divv\boldsymbol\phi|+|\mathbf{u}\cdot\nabla\divv\boldsymbol\phi|\leq CM(t)\big(|\nabla\boldsymbol\phi|+r|\nabla^2\boldsymbol\phi|\big)\leq \frac{CM(t)}{r^2}.
\]
In view of \eqref{3.12}, the second integral on the right of \eqref{4.18} is therefore bounded by
\begin{equation}\label{4.19}
 C\int_0^T\xi_T(t)M(t)\,\mathrm{d}t\int_\varepsilon^R\frac{\mathrm{d}r}{r}\leq CT\mathcal A(T)\log\frac R\varepsilon,
\end{equation}
where we have used $0\leq\xi_T\leq T$. Combining the above estimates yields \eqref{4.16}.
\end{proof}

%%%%%%%%%%%%%%%%%%%%%%%%%%%%%%%%%%%%%%%%%%%%%%%%%%%%%%%%%%%%%%%%%%%%%%%%%%%%%%%%
\section{Proofs of the main theorems}\label{sec5}

If either \eqref{1.18} or \eqref{1.21} were to fail, then for some $r_0>0$ and $0<T\leq T_0$ we would have
\[
 \mathbb D\mathbf{u}\in L^1(0,T;L^\infty(U)), \quad\text{that is, }  M\in L^1(0,T).
\]
We may therefore argue by contradiction under the local assumptions in \eqref{3.1}.

\subsection{A necessary condition on the initial pressure}

The identity $\mathcal L\mathbf W=0$ in \eqref{4.8} allows us to bound the viscous term uniformly in both radii.
The only logarithmic contribution therefore comes from the pressure equation. 
Thanks to the additional factor $T$ in \eqref{4.19}, this contribution to the bound for $|J_0|$ is at most $C\mathcal A(T)\log(R/\varepsilon)$.
Since $\mathcal A(T)\to0$ as $T\downarrow0$, \eqref{4.16} and \eqref{4.15} yield the following necessary condition on the initial pressure.

\begin{proposition}\label{necessary}
Let $(\rho,\mathbf{u})\in\mathcal S_{T_0}(\rho_0,\mathbf{u}_0)$ satisfy \eqref{3.1} for some $0<T\leq T_0$, and let $R_*$ be as in Lemma \ref{l3.3}. 
In the polar coordinates \eqref{1.12}, we write $\rho_0(r,\theta)$ for the zero extension of $\rho_0$.
Then the logarithmic average of the angular pressure integral satisfies
\begin{equation}\label{5.1}
 \frac{1}{\log(R/\varepsilon)}\int_\varepsilon^R\left(\int_0^\pi P(\rho_0(r,\theta))\sin(2\theta)\,\mathrm{d}\theta\right)\frac{\mathrm{d}r}{r}
 \longrightarrow0\quad\text{as }\varepsilon/R\downarrow0,
\end{equation}
uniformly for $0<R<R_*$.

If in addition the initial density admits a representative bounded near $\mathbf{x}_*$ with radial limits
\[
 \lim_{r\downarrow0}\rho_0(r,\theta)=g(\theta)\quad\text{for a.e. }\theta\in(0,\pi),
\]
then the limiting angular profile $g$ satisfies
\begin{equation}\label{5.2}
 \int_0^\pi P(g(\theta))\sin(2\theta)\,\mathrm{d}\theta=0.
\end{equation}
\end{proposition}

\begin{proof}
Since $\rho_0$ has been extended by zero outside $\Omega$ and $P(0)=0$, rewriting \eqref{4.15} in polar coordinates gives
\[
 \int_\varepsilon^R\left(\int_0^\pi P(\rho_0(r,\theta))\sin(2\theta)\,\mathrm{d}\theta\right)\frac{\mathrm{d}r}{r}=-J_0+O(1).
\]
Dividing by $\log(R/\varepsilon)$, we see that it suffices to prove $J_0/\log(R/\varepsilon)\to0$ as $\varepsilon/R\downarrow0$ uniformly for $0<R<R_*$.

Choose $0<\tau\leq T$ sufficiently small that $\mathcal A(\tau)\leq1$. Applying \eqref{4.16} on $(0,\tau)$ and dividing by $\tau\log(R/\varepsilon)$, we obtain
\[
 \frac{|J_0|}{\log(R/\varepsilon)}\leq C\mathcal A(\tau)+\frac{C}{\tau\log(R/\varepsilon)}\left[\left(1+\frac{R_*^2}{\tau}\right)\mathcal A(\tau)
 +\int_0^\tau\|\nabla\mathbf{u}(t)\|_{L^2}^2\,\mathrm{d}t\right].
\]
Letting $\varepsilon/R\downarrow0$ first, we deduce that
\[
 \limsup_{\varepsilon/R\downarrow0}\frac{|J_0|}{\log(R/\varepsilon)}\leq C\mathcal A(\tau).
\]
Since $R_*$ and $C$ are independent of $\tau$ and $\mathcal A(\tau)\to0$ as $\tau\downarrow0$, we conclude that \eqref{5.1} holds.

To derive \eqref{5.2}, fix $R\in(0,R_*)$. With the change of variables
\[
 r=R\left(\frac{\varepsilon}{R}\right)^y,\qquad \frac{\mathrm{d}r}{r}=-\log\frac R\varepsilon\,\mathrm{d}y,
\]
we rewrite \eqref{5.1} as
\[
 \int_0^1\!\!\int_0^\pi P\Big(\rho_0\big(R(\varepsilon/R)^y,\theta\big)\Big)\sin(2\theta)\,\mathrm{d}\theta\,\mathrm{d}y
 \longrightarrow0 \quad\text{as }\varepsilon\downarrow0.
\]
Since $R(\varepsilon/R)^y\to0$ for every $y\in(0,1)$, the assumed radial limits and the local boundedness of $\rho_0$
allow us to pass to the limit by dominated convergence, yielding \eqref{5.2}.
\end{proof}

\subsection{Applications to the two classes of initial data}

\begin{figure}[htb]
\centering
\begin{tikzpicture}[scale=.94,>=stealth,font=\small,line cap=round,line join=round]
\useasboundingbox (-3.3,-1.35) rectangle (14.6,3.96);
\definecolor{profileBlue}{RGB}{35,87,138}
\definecolor{profileRust}{RGB}{164,76,34}
\begin{scope}
 \coordinate (O) at (0,0);
 \coordinate (A) at (100:3);
 \coordinate (C) at ({0.985/tan(58)},.985);
 \coordinate (D) at (.442,1.97);
 \begin{scope}
  \clip (0,5) circle (5);
  \fill[black!6] (O) .. controls (C) and (D) .. (A)
    arc (100:180:3) -- cycle;
  \fill[profileBlue!10] (O) .. controls (C) and (D) .. (A)
    arc (100:0:3) -- cycle;
  \draw[black!35] (0,0) circle (3);
 \end{scope}
 \draw[->,black!70] (-3.12,0)--(3.24,0) node[right,text=black] {$s$};
 \draw[thick] (0,0) arc (-90:-127:5);
 \draw[thick] (0,0) arc (-90:-53:5) node[right] {$\partial\Omega$};
 \draw[thick,profileBlue] (O) .. controls (C) and (D) .. (A)
       node[above] {$\Gamma_0$};
 \draw[black!70,dashed] (O)--(58:3.13)
       node[above right=-1pt,text=black] {$\theta=\alpha$};
 \draw[->] (0.9,0) arc (0:58:0.9);
 \node at (27:1.14) {$\alpha$};
 \node at (1.65,1.32) {$\Omega_1$};
 \node at (-1.22,1.34) {$\Omega_2$};
 \fill (O) circle (1.45pt) node[below=1.5pt] {$\mathbf{x}_*$};
 \node at (0,-1.0) {(a) Transverse interface};
\end{scope}
\begin{scope}[xshift=8.0cm]
 \fill[profileBlue!10] (0,1.74)
     plot[domain=0:2.8,samples=51] (\x,{1.74+1.13*sin(360*\x/5.6)}) -- cycle;
 \fill[profileRust!9] (2.8,1.74)
     plot[domain=2.8:5.6,samples=51] (\x,{1.74+1.13*sin(360*\x/5.6)}) -- cycle;
 \draw[black!45,densely dashed] (0,2.87)--(1.4,2.87)--(1.4,0)
      (0,.61)--(4.2,.61)--(4.2,0) (2.8,0)--(2.8,1.74) (5.6,0)--(5.6,1.74);
 \draw[black!50] (0,1.74)--(5.6,1.74);
 \draw[->] (0,0)--(6.04,0) node[right] {$\theta$};
 \draw[->] (0,0)--(0,3.36) node[above] {$g(\theta)$};
 \node[left] at (0,2.87) {$\bar\rho+\delta$};
 \node[left] at (0,1.74) {$\bar\rho$};
 \node[left] at (0,.61) {$\bar\rho-\delta$};
 \foreach \xx/\tick in {0/0,1.4/{\pi/4},2.8/{\pi/2},4.2/{3\pi/4},5.6/{\pi}}
  \draw (\xx,0)--(\xx,-.06) node[below=1pt] {$\tick$};
 \draw[thick,profileBlue] plot[domain=0:2.8,samples=51] (\x,{1.74+1.13*sin(360*\x/5.6)});
 \draw[thick,profileRust] plot[domain=2.8:5.6,samples=51] (\x,{1.74+1.13*sin(360*\x/5.6)});
 \node at (2.8,-1.0) {(b) A single boundary singularity};
\end{scope}
\end{tikzpicture}
\caption[Limiting densities along rays from the boundary]{(a) The tangent to
$\Gamma_0$ at $\mathbf{x}_*$ separates the directions with limiting densities
$\rho_1$ and $\rho_2$. (b) The limiting density in \eqref{1.19}
lies above the boundary trace $\bar\rho$ for $0<\theta<\pi/2$ and below
it for $\pi/2<\theta<\pi$.}
\label{fig}
\end{figure}
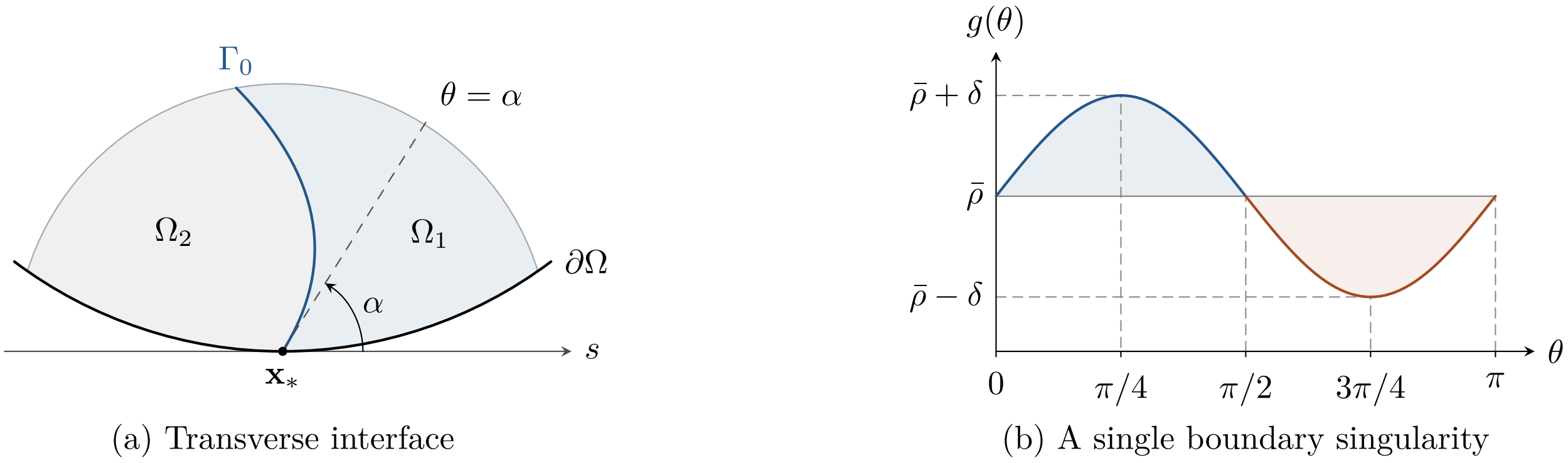

By Proposition~\ref{necessary}, the proofs of \eqref{1.18} and \eqref{1.21} reduce to showing that the corresponding limiting angular profiles violate \eqref{5.2}.
Figure~\ref{fig} illustrates the two cases. 
In Theorem~\ref{t1.1}, the limiting density is a step function of the angle of approach, whereas in Theorem~\ref{t1.2}, it varies smoothly with the angle.

\begin{proof}[Proof of Theorem \ref{t1.1}]
Let $\theta=\alpha$ denote the tangent ray to $\Gamma_0$ at $\mathbf{x}_*$ pointing into $\Omega$ (see Figure~\ref{fig}(a)).
By transversality, $0<\alpha<\pi$ and $\Gamma_0$ is locally the graph $s=f(h)$, with $f(0)=0$ and $f'(0)=\cot\alpha$.
After relabeling if necessary, we assume that $\Omega_1$ lies on the side $s>f(h)$.

Recall that $\mathbf{x}_*=(0,-1)^\top$, so that $\mathbf{x}=(s,h-1)^\top$ in the local coordinates \eqref{1.12}. 
For each fixed $\theta\in(0,\pi)$, the portion of the ray inside $\Omega$ is determined by
\[
 s^2+(h-1)^2<1\quad\Longleftrightarrow\quad
 r^2<2h\quad\Longleftrightarrow\quad 0<r<2\sin\theta.
\]
Comparing the $s$-coordinates of the ray and $\Gamma_0$ at the same height $h=r\sin\theta$, we find
\[
 \frac{s-f(h)}{h}=\cot\theta-\frac{f(h)}{h}\longrightarrow\cot\theta-\cot\alpha\quad\text{as }r\downarrow0.
\]
Since the cotangent is strictly decreasing on $(0,\pi)$, the ray lies in $\Omega_1$ if $\theta<\alpha$ and in
$\Omega_2$ if $\theta>\alpha$ for sufficiently small $r$.

To apply \eqref{1.17} along these rays, we first choose a representative of $\rho_0$ with pointwise one-sided limits at $\mathbf{x}_*$.
At every Lebesgue point $\mathbf{x}\in\Omega_i\cap B_R$ of $\rho_0$, we have
\[
 |\rho_0(\mathbf{x})-\rho_i|=\lim_{\sigma\downarrow0}\frac{1}{\pi\sigma^2}\int_{B_\sigma(\mathbf{x})}|\rho_0(\mathbf{y})-\rho_i|\,\mathrm{d}\mathbf{y}
 \leq\|\rho_0-\rho_i\|_{L^\infty(\Omega_i\cap B_R)},
\]
since $B_\sigma(\mathbf{x})\subset\Omega_i\cap B_R$ for sufficiently small $\sigma$.
Redefining $\rho_0$ to be $\rho_i$ at the non-Lebesgue points in $\Omega_i$ and zero on $\Gamma_0$, we obtain a representative for which
the above bound holds throughout $\Omega_i\cap B_R$.
Hence, by \eqref{1.17},
\[
 \lim_{\substack{\mathbf{x}\to\mathbf{x}_*\\ \mathbf{x}\in\Omega_i}}\rho_0(\mathbf{x})=\rho_i,\qquad i=1,2.
\]
Consequently,
\[
 g(\theta)=\lim_{r\downarrow0}\rho_0(r,\theta)=
 \begin{cases}
  \rho_1,&0<\theta<\alpha,\\ \rho_2,&\alpha<\theta<\pi.
 \end{cases}
\]

Since $\sin(2\theta)$ has zero integral over $(0,\pi)$, we obtain
\[
 \int_0^\pi P(g(\theta))\sin(2\theta)\,\mathrm{d}\theta=\big(P(\rho_1)-P(\rho_2)\big)
 \int_0^\alpha\sin(2\theta)\,\mathrm{d}\theta=\big(P(\rho_1)-P(\rho_2)\big)\sin^2\alpha\ne0.
\]
This contradicts \eqref{5.2} and hence proves \eqref{1.18}.
\end{proof}

When $\alpha=\pi/2$, the jump in $g$ occurs precisely where the weight $\sin(2\theta)$ in \eqref{5.2} changes sign. 
For the initial density \eqref{1.19} in Theorem~\ref{t1.2}, the angular profile $g$ varies smoothly with $\theta$ and passes through $\bar\rho$
at the same angle (see Figure~\ref{fig}(b)).

\begin{proof}[Proof of Theorem \ref{t1.2}]
Setting $g(\theta)=\bar\rho+\delta\sin(2\theta)$ and recalling that $s=r\cos\theta$ and $h=r\sin\theta$, we rewrite \eqref{1.19} as
\[
 \rho_0(\mathbf{x})=\bar\rho+\delta\frac{s(2h-r^2)}{r^2}
 =\bar\rho+2\delta s\left(\frac{h}{r^2}-\frac12\right)=\bar\rho+\delta\big(\sin(2\theta)-s\big)
 =g(\theta)-\delta s.
\]
Clearly, $\rho_0\in C^\infty(\overline\Omega\setminus\{\mathbf{x}_*\})$.
As in \eqref{4.9}, the factor $h/r^2-1/2$ vanishes on the circle $r^2=2h$ away from $\mathbf{x}_*$.
Thus $\rho_0=\bar\rho$ on $\partial\Omega\setminus\{\mathbf{x}_*\}$, and the perturbation has zero mean by oddness in $s$.
Moreover, since $0<r<2\sin\theta$ in $\Omega$,
\[
 |\rho_0-\bar\rho|=\delta(2\sin\theta-r)|\cos\theta|\leq\delta|\sin(2\theta)|\leq\delta.
\]
Since the correction $-\delta s$ is smooth, it suffices to examine the regularity of $g(\theta)$ near $\mathbf{x}_*$.
Using $|\nabla\theta|=1/r$, we obtain
\[
 \int_\Omega\big|\nabla[g(\theta)]\big|^p\,\mathrm{d}\mathbf{x}=\int_0^\pi\int_0^{2\sin\theta}
 \frac{|g'(\theta)|^p}{r^p}\,r\,\mathrm{d}r\,\mathrm{d}\theta=(2\delta)^p\int_0^\pi\int_0^{2\sin\theta}
 |\cos(2\theta)|^p r^{1-p}\,\mathrm{d}r\,\mathrm{d}\theta.
\]
For $1\leq p<2$, the last expression is bounded by $C_p\delta^p$, and hence $\|\nabla\rho_0\|_{L^p}\leq C_p\delta$.
Together with the above $L^\infty$ bound, this yields \eqref{1.20}.

Finally, since $s=r\cos\theta\to0$ as $r\downarrow0$, we have $\rho_0(r,\theta)\to g(\theta)$ for every $\theta\in(0,\pi)$.
Using $\int_0^\pi\sin(2\theta)\,\mathrm{d}\theta=0$ and the strict monotonicity of $P$, we find
\[
 \int_0^\pi P(g(\theta))\sin(2\theta)\,\mathrm{d}\theta=\int_0^\pi\big(P(g(\theta))-P(\bar\rho)\big)\sin(2\theta)\,\mathrm{d}\theta
 =\frac1\delta\int_0^\pi\big(P(g(\theta))-P(\bar\rho)\big)\big(g(\theta)-\bar\rho\big)\,\mathrm{d}\theta>0.
\]
This again contradicts \eqref{5.2}, establishing \eqref{1.21}.
\end{proof}

%%%%%%%%%%%%%%%%%%%%%%%%%%%%%%%%%%%%%%%%%%%%%%%%%%%%%%%%%%%%%%%%%%%%%%%%%%%%%%%%
\appendix
\section{The effective viscous flux and the choice of the angular factor}\label{app}

In Section~\ref{sec4}, the angular factor $\sin(2\theta)$ arises naturally from the divergence of the field $\mathbf W$ in \eqref{4.7}. 
Interestingly, the same angular factor appears in the boundary kernel for the vorticity.
To see why, we return to the pressure-induced component of the effective viscous flux discussed in Section~\ref{strategy}.

\medskip
\noindent\textit{From the effective viscous flux to the vorticity kernel.}
For a smooth pressure $P$ on $\overline\Omega$, set $g=P-\bar P$ and let $\mathbf v$ solve
\[
 \mathcal L\mathbf v=\nabla g\quad\text{in }\Omega,\qquad \mathbf v=\mathbf0\quad\text{on }\partial\Omega.
\]
Set $\nu=2\mu+\lambda$ and $F_g=\nu\divv\mathbf v-g$.
Then $\mathbf v$ and $F_g$ correspond to $\mathbf u_s$ and $F_s$ in \cite[(2.6)--(2.8)]{WZdisk}, respectively.

We can now recover the vorticity $\omega_g=\curl\mathbf v$ from the integral representation of $F_g$.
Identifying $\mathbf x$ with $z=x_1+ix_2$ and writing $\mathrm{d}A$ for planar measure, we claim that
\begin{equation}\label{A.1}
 F_g(z)+i\mu\omega_g(z)=-\frac{2\mu}{\pi(\nu+\mu)}\int_\Omega\frac{g(\zeta)}{(1-z\bar\zeta)^2}\,\mathrm{d}A(\zeta),\qquad |z|<1.
\end{equation}
The real part of \eqref{A.1} follows from \cite[Lemma~2.5, (2.9) and the proof of (2.10)]{WZdisk},
and the imaginary part is obtained by harmonic conjugation.
Indeed, $\nabla F_g=-\mu\nabla^\perp\omega_g$ shows that $\mu\omega_g$ is a harmonic conjugate of $F_g$, while the
corresponding conjugate on the right-hand side is obtained by taking the imaginary part of $(1-z\bar\zeta)^{-2}$.
Both vanish at $z=0$, since the kernel is real there and, by the no-slip condition,
\[
 \omega_g(0)=\frac1\pi\int_\Omega\omega_g\,\mathrm{d}A=0.
\]
To identify the angular factors associated with $F_g$ and $\mu\omega_g$, let $z=-i\sigma$ approach $\mathbf x_*$ as $\sigma\uparrow1$.
Writing $\zeta=s+i(h-1)$ in the coordinates \eqref{1.12}, we obtain, for $r>0$,
\[
 -\frac{1}{(1-z\bar\zeta)^2}=-\frac{1}{(1-\sigma+\sigma h+i\sigma s)^2} \longrightarrow -\frac{1}{(h+is)^2}=\frac{\cos(2\theta)+i\sin(2\theta)}{r^2}.
\]
Thus the angular factor associated with the effective viscous flux is $\cos(2\theta)$, while its harmonic conjugate gives rise to $\sin(2\theta)$. 
As observed in \eqref{1.24}, the latter detects every transverse jump. In particular, recalling \eqref{4.8}, we find that
\[
 \operatorname{Im}\left(-\frac{1}{(h+is)^2}\right)=\frac{\sin(2\theta)}{r^2}=-\divv\mathbf W.
\]

\medskip
\noindent\textit{Connection with the Lam\'e Poisson kernel.}
The Poisson kernel for the Lam\'e system provides a natural explanation for both the divergence of $\mathbf W$ and the cancellation $\mathcal L\mathbf W=\mathbf0$.
Indeed, by \cite[(5.9)--(5.10)]{MMMM14}, the Poisson kernel in the half-plane $h>0$ is given by
\begin{equation}\label{A.2}
 \mathcal P(s,h)=\frac{2\mu}{\pi(\nu+\mu)}\left(\frac{h}{r^2}I+\frac{\mu+\lambda}{\mu}\frac{h\,\mathbf y\otimes\mathbf y}{r^4}\right),
 \qquad \mathbf y=(s,h)^\top,
\end{equation}
where $I$ is the identity matrix.

Since $hy_j/r^4$ is homogeneous of degree $-2$, each column of the second term is divergence-free by \eqref{4.6}.
Thus, for the tangential and inward normal directions $\mathbf e_1$ and $\mathbf e_2$, respectively, we have
\[
 \frac{\pi(\nu+\mu)}{2\mu}\divv(\mathcal P\mathbf e_1)=\partial_s\left(\frac h{r^2}\right),\qquad
 \frac{\pi(\nu+\mu)}{2\mu}\divv(\mathcal P\mathbf e_2)=\partial_h\left(\frac h{r^2}\right).
\]
To relate these derivatives to the limiting kernel in \eqref{A.1}, set $w=h+is$, so that $h/r^2=\operatorname{Re}(1/w)$.
By the Cauchy--Riemann equations, we have
\begin{equation}\label{A.3}
 \begin{aligned}
 \divv(\mathcal P\mathbf e_2)-i\divv(\mathcal P\mathbf e_1)
 =\frac{2\mu}{\pi(\nu+\mu)}
 (\partial_h-i\partial_s)\operatorname{Re}\frac1w
 &=\frac{2\mu}{\pi(\nu+\mu)}
 \left(\partial_h\operatorname{Re}\frac1w
 +i\partial_h\operatorname{Im}\frac1w\right)\\
 &=\frac{2\mu}{\pi(\nu+\mu)}\partial_h\left(\frac1w\right)
 =-\frac{2\mu}{\pi(\nu+\mu)}\frac1{(h+is)^2}.
 \end{aligned}
\end{equation}
Thus the divergence of the normal column gives the kernel for $F_g$, while the negative divergence of the tangential column gives that for $\mu\omega_g$.

Comparing \eqref{A.2} with \eqref{4.7}, we see that the field $\mathbf W$ constructed in
Section~\ref{sec4-1} is precisely the normalized tangential column of the Lam\'e Poisson kernel,
\[
 \mathbf W=\frac{\pi(\nu+\mu)}{2\mu} \mathcal P(s,h)\mathbf e_1.
\]
The radial term in \eqref{A.2} thus ensures that $\mathcal L\mathbf W=\mathbf0$ without altering the divergence of $\mathbf W_0$. By \eqref{4.15},
the curvature correction in \eqref{4.9} and the cutoffs in \eqref{4.11} contribute only a bounded error to $J_0$, preserving the leading singularity $\divv\mathbf W=-\sin(2\theta)/r^2$.

\section*{Conflict of Interest}
The author declares no conflict of interest.

\section*{Data Availability}
No datasets were generated or analyzed during the current study.

\section*{AI Declaration}

Perepelitsa's work on the no-slip problem in a half-space \cite{P10,P14} led the author to ask whether the half-plane ill-posedness result could be extended to the unit disk
with the deformation tensor $\mathbb D\mathbf{u}$ in place of the full velocity gradient $\nabla\mathbf{u}$.
Motivated by earlier investigations of Poisson representations for Laplace's equation and the Lam\'e system, as well as the simplified model in \cite{HP09}, 
the author proposed using a special test field to extract the singular contribution of the initial pressure.

Generative AI tools assisted in reformulating the particle path argument in Eulerian form (Section~\ref{sec3}) and
suggested how to extend the analysis to finite-energy weak solutions under local control of $\mathbb D\mathbf{u}$.
To find a suitable test field, the author used these tools to check whether candidate fields satisfied the required conditions. 
The author subsequently rederived the test field and clarified its connection with earlier joint work on the Dirichlet problem \cite{WZhalf,WZdisk}
(see Sections~\ref{strategy} and~\ref{sec4-1}, as well as Appendix~\ref{app}).
These tools were also used to polish the English, search the literature and write the TikZ code for the schematic figures.
The author takes full responsibility for the content of this paper.

\end{document}